\documentclass[12pt]{amsart}
\counterwithin{equation}{section}

\allowdisplaybreaks

\usepackage{amsmath,amssymb,amsfonts,amsbsy,amsthm}
\usepackage[all]{xy}
\usepackage{tikz}
\usepackage{enumerate}
\definecolor{linkred}{rgb}{0.7,0.2,0.2}
\definecolor{linkblue}{rgb}{0,0.2,0.6}
\definecolor{linkgreen}{rgb}{0,0.6,0.2}
\usepackage[colorlinks,plainpages,
    linkcolor=linkblue,
    citecolor=linkgreen,
    urlcolor=linkred]{hyperref}
\hypersetup{pdftitle={Positivity of the iCanonical Basis in Type AI}}
\usepackage{zref-clever}

\zcsetup{
	cap,                      
	nameinlink=false,         
	lastsep = {, and }        
}

\zcRefTypeSetup{cor}{
	Name-sg = Corollary ,
	name-sg = corollary ,
	Name-pl = Corollaries ,
	name-pl = corollaries ,
}
\zcRefTypeSetup{defin}{
	Name-sg = Definition ,
	name-sg = definition ,
	Name-pl = Definitions ,
	name-pl = definitions ,
}
\zcRefTypeSetup{enumi}{
	Name-sg = {} ,
	name-sg = {} ,
	Name-pl = {} ,
	name-pl = {} ,
}
\zcRefTypeSetup{equation}{
	Name-sg = {} ,
	name-sg = {} ,
	Name-pl = {} ,
	name-pl = {} ,
}
\zcRefTypeSetup{eg}{
	Name-sg = Example ,
	name-sg = example ,
	Name-pl = Examples ,
	name-pl = examples ,
}
\zcRefTypeSetup{lem}{
	Name-sg = Lemma ,
	name-sg = lemma ,
	Name-pl = Lemmas ,
	name-pl = lemmas ,
}
\zcRefTypeSetup{prop}{
	Name-sg = Proposition ,
	name-sg = proposition ,
	Name-pl = Propositions ,
	name-pl = propositions ,
}
\zcRefTypeSetup{rem}{
	Name-sg = Remark ,
	name-sg = remark ,
	Name-pl = Remarks ,
	name-pl = remarks ,
}
\zcRefTypeSetup{theo}{
	Name-sg = Theorem ,
	name-sg = theorem ,
	Name-pl = Theorems ,
	name-pl = theorems ,
}

\zcsetup{
	countertype = {
		enumi=item, enumii=item, enumiii=item, enumiv=item
	},
	counterresetby = {
		enumii=enumi, enumiii=enumii, enumiv=enumiii
	}
}
\zcRefTypeSetup{item}{
	Name-sg = {} ,
	name-sg = {} ,
	Name-pl = {} ,
	name-pl = {} ,
}

\AddToHook{env/cor/begin}{\zcsetup{countertype={theo=cor}}}
\AddToHook{env/defin/begin}{\zcsetup{countertype={theo=defin}}}
\AddToHook{env/eg/begin}{\zcsetup{countertype={theo=eg}}}
\AddToHook{env/lem/begin}{\zcsetup{countertype={theo=lem}}}
\AddToHook{env/prop/begin}{\zcsetup{countertype={theo=prop}}}
\AddToHook{env/rem/begin}{\zcsetup{countertype={theo=rem}}}

\newcommand{\cref}[1]{\zcref{#1}}
\newcommand{\Cref}[1]{\zcref[S]{#1}}

\newtheorem{theo}{Theorem}[section]
\newtheorem{prop}[theo]{Proposition}
\newtheorem{lem}[theo]{Lemma}
\newtheorem{cor}[theo]{Corollary}

\theoremstyle{definition}
\newtheorem{defin}[theo]{Definition}
\newtheorem{rem}[theo]{Remark}
\newtheorem{eg}[theo]{Example}

\def\U{\dot{\mathbf{U}}^{\mathrm{i}}}
\def\A{\mathcal{A}}
\def\Z{\mathbb{Z}}
\def\N{\mathbb{N}}
\def\Q{\mathbb{Q}}
\def\C{\mathbb{C}}
\def\id{\mathrm{id}}
\def\ord{\operatorname{ord}}
\def\wt{\operatorname{wt}}
\def\tr{\operatorname{Tr}}
\def\Hom{\operatorname{Hom}}
\def\Ext{\operatorname{Ext}}
\def\End{\operatorname{End}}
\def\htg{\operatorname{ht}}
\newcommand{\sh}[1]{\langle #1\rangle}

\begin{document}

\title[Positivity in type AI]{Positivity of the $\mathrm{i}$Canonical Basis in Type AI}

\author{Yaolong Shen}
\address[Yaolong Shen]{School of Mathematical Sciences, Key Laboratory of MEA (Ministry of Education)
	\& Shanghai Key Laboratory of PMMP, East China Normal University, Shanghai 200241,
	China}
\email{yaolongshen3555@gmail.com}

\begin{abstract}
We prove positivity of multiplication in the $\mathrm{i}$canonical
basis of the modified $\mathrm{i}$quantum group of split type AI
and positivity of its action on tensor products of simple
highest weight modules. For sufficiently large $r$, we realize
the multiplication coefficients as coefficients of composition
of $U_{-q}(\mathfrak{so}_{2r})$-module homomorphisms between
tensor products of half-spin modules. We also give an explicit formula for the
structure constants in terms of dimensions of graded $\Ext$
groups in Webster's tensor product categories.
\end{abstract}

\maketitle

\setcounter{tocdepth}{1}
\tableofcontents

\section{Introduction}\label{intro}

Lusztig \cite{Lu90} proved that, for a quantum group of simply laced
finite type, the structure constants for multiplication in the
canonical basis of its negative half belong to $\N[q,q^{-1}]$.
Here $\N$ denotes the set of nonnegative integers. In the
categorification by quiver Hecke algebras \cite{KL,Rou} over $\C$,
the elements of this basis correspond to the isomorphism classes
of self-dual indecomposable projective modules \cite{VV,Rou12}.
On tensor products of simple highest weight modules, the canonical
basis elements of the modified quantum group act by matrices over
$\N[q,q^{-1}]$ in the canonical basis \cite{Can},
\cite[Theorem~2.12(2)]{BWT}, \cite[Theorem~7.4]{FH}.

A symmetric pair $(\mathfrak g,\mathfrak g^\theta)$ gives rise to
a quantum symmetric pair $(\mathbf{U},\mathbf{U}^{\mathrm{i}})$, with
$\mathbf{U}^{\mathrm{i}}$ a coideal subalgebra of the quantum group
$\mathbf{U}$ \cite{Let,Kolb}. Bao and Wang \cite{BWfinite,BW}
constructed the $\mathrm{i}$canonical basis of the modified $\mathrm{i}$quantum
group $\U$. For quasi-split pairs of types $A$, $D$ and $E$, Wang
\cite[\S9(1)]{Wang} conjectured positivity properties of
this basis for suitable parameters.

Among quasi-split symmetric pairs with $\mathfrak g$ simple and
simply laced, positivity of multiplication in arbitrary rank was
previously known only in type AIII. In this case, Li and Wang
proved positivity of multiplication in the geometrically
constructed $\mathrm{i}$canonical basis
\cite[Theorems~5.6 and~6.12]{LW} and positivity of its action
on tensor powers of the natural module
\cite[Corollary~5.14 and Remark~6.13]{LW}.
Fan and Li proved positivity of the coaction
\cite[Theorems~4.3.1 and~5.2.1]{FanLi}.
For tensor products of simple highest weight modules,
Bao \cite[Theorem~0.1, $l=0$]{Bao} proved positivity of the expansion
of the $\mathrm{i}$canonical basis in the ordinary canonical basis.

In this paper, we prove positivity of multiplication in the
$\mathrm{i}$canonical basis and positivity of its action on
tensor products of simple highest weight modules in split type AI.
Type AI plays a fundamental role in the theory of quantum symmetric
pairs and has been studied extensively. For related work in type AI, see for example
\cite{GK,No,Wen12,ST,CS,Song,BoK,SSSsub,SSSskein,SSX}.

Fix $m\geq2$ and an indeterminate $q$, and let
$\mathbf{U}=U_q(\mathfrak{sl}_m)$. The subalgebra
$\mathbf{U}^{\mathrm{i}}$ is generated by
\[
       B_i=F_i+q^{-1}E_iK_i^{-1},\qquad 1\leq i\leq m-1.
\]
Let $P$ be the weight lattice of $\mathfrak{sl}_m$. We denote by
$1_\zeta$, $\zeta\in P/2P$, the weight idempotents of $\U$, and by
$\dot{\mathbf{B}}^\mathrm{i}$ the $\mathrm{i}$canonical basis of $\U$
defined in \cref{idef}. Our first main result concerns
multiplication in $\U$.

\begin{theo}[\cref{main}]\label{introtheorem}
For any $X,Y\in\dot{\mathbf{B}}^\mathrm{i}$, we have
\[
 XY=\sum_{Z\in\dot{\mathbf{B}}^\mathrm{i}}m_{X,Y}^Z Z,\qquad
                      m_{X,Y}^Z\in\N[q,q^{-1}].
\]
\end{theo}

For $m=2$, Chen and Wang \cite{CW} gave explicit formulas for
products of $\mathrm{i}$divided powers. In this case,
\cref{introtheorem} follows from the nil-Brauer categorification
of Brundan, Wang and Webster \cite[Theorem~4.23]{NB}. For arbitrary
$m$, the classes of indecomposable $1$-morphisms in their
categorification of $\U$ form a basis with positive structure
constants \cite[Theorems~5.10 and~6.18]{BWW}. For $m\geq3$,
it remains conjectural that in characteristic zero this basis
coincides with the $\mathrm{i}$canonical basis of $\U$ \cite{BWW}.

To prove \cref{introtheorem}, we use the commuting actions of
$\mathbf{U}^{\mathrm{i}}$ and $U_{-q}(\mathfrak{so}_{2r})$ on the
$m$th tensor power of the spin representation studied by Wenzl
\cite{Wen12,Wen} and by Bodish and Motorin \cite{Spin}. With $m$ fixed,
a normalized trace recovers the bilinear form of Bao and Wang
as $r\to\infty$ by \eqref{spinlimit}. This allows us to reduce
\cref{introtheorem} to positivity of composition of
$U_{-q}(\mathfrak{so}_{2r})$-module homomorphisms between tensor
products of half-spin modules (\cref{composition}). We prove
the latter using Webster's tensor product categorification
\cite{Can,Knot,Kos}. The substitution $q\mapsto -q$ cancels the
alternating signs in the Euler characteristics of the linear
projective resolutions in \cref{linearity}. The resulting formula
\eqref{multformula} expresses $m_{X,Y}^Z$ in terms of dimensions
of graded $\Ext$ groups. The bound \eqref{rankbound} on $r$
depends only on $m$ and the labels of $X,Y,Z$.

Let $P^+$ be the set of dominant weights in $P$ and let
$L(\lambda)$ be the simple $\mathbf{U}$-module of highest weight
$\lambda\in P^+$. For a sequence $\Lambda=(\lambda_1,\ldots,\lambda_l)$
of dominant weights, put
\[
       T_\Lambda=L(\lambda_1)\otimes\cdots\otimes L(\lambda_l).
\]
We regard $T_\Lambda$ as a $\U$-module by restriction, with
$1_\zeta$ acting as the projection onto the sum of the weight
spaces of weights in $\zeta$. Denote its $\mathrm{i}$canonical
basis by $\mathbf{B}^\mathrm{i}(T_\Lambda)$ \cite{BWfinite,BW}.

\begin{theo}[\cref{modaction}]\label{intromodaction}
For $X\in\dot{\mathbf{B}}^\mathrm{i}$ and
$u\in\mathbf{B}^\mathrm{i}(T_\Lambda)$, we have
\[
       Xu\in\sum_{v\in\mathbf{B}^\mathrm{i}(T_\Lambda)}
                         \N[q,q^{-1}]\,v .
\]
\end{theo}

For $m=2$ and $d\geq2$, Bodish, Brundan and Elias
\cite{BBE} realized the $\mathrm{i}$canonical basis
of $L(d\omega_1)$ using the cyclotomic nil-Brauer category and
extended singular Soergel bimodules of type $D_d$.

For a simple module $L(\lambda)$, \cref{intromodaction} follows
from \cref{introtheorem} in the same rank. Let $v_\lambda$ be the
highest weight vector in the canonical basis of $L(\lambda)$
and let $\bar\lambda$ be the class of $\lambda$ in $P/2P$.
By Watanabe's stability theorem
\cite[Theorem~6.2.8 and Remark~6.2.9]{Wata}, the nonzero images of
the $\mathrm{i}$canonical basis under the map
\[
 \U1_{\bar\lambda}\longrightarrow L(\lambda),\qquad
             x1_{\bar\lambda}\longmapsto xv_\lambda ,
\]
are distinct and form the $\mathrm{i}$canonical basis of
$L(\lambda)$. Each matrix entry of $X$ on $L(\lambda)$ is therefore
a single structure constant for multiplication (\cref{modsimple}).

For general $\Lambda$, we embed $T_\Lambda$ into a tensor product
$T$ of exterior powers of the natural module so that
$\mathbf{B}^\mathrm{i}(T_\Lambda)\subseteq\mathbf{B}^\mathrm{i}(T)$.
By \cref{modprojectionlemma}, $T$ is a subquotient of a simple
module of higher rank and inherits its $\mathrm{i}$canonical basis
from that module. Positivity therefore descends to $T$ and
restricts to $T_\Lambda$.

\subsection*{Acknowledgment}
The author thanks E. Bodish and R. Xiong for helpful discussions. YS is supported by the Natural Science Foundation of Shanghai (No. 26QM1407200) and the Science and Technology Commission of Shanghai Municipality (No. 22DZ2229014).

\subsection*{AI disclosure}
The main ideas arose from several discussions with E. Bodish
at the University of Ottawa, where the author was a postdoctoral
fellow. The author used Codex and Claude interactively to
understand Webster's results on tensor product categorification
\cite{Can,Knot,Kos}. These tools also helped the author develop
several technical proofs and prepare the exposition and the
\LaTeX{} source. The author reviewed and verified all AI-assisted
material retained in the paper and takes full responsibility for
its content.

\section{Preliminaries}\label{leading}

In this section, we review the basic notation and give a criterion
for recognizing $\mathrm{i}$canonical basis elements by their norms.
By \cref{form,rigidity}, an integral element $x\in\U1_\zeta$
fixed by the coideal bar $\psi_\mathrm{i}$ belongs to the
$\mathrm{i}$canonical basis up to sign if
$(x,x)_\mathrm{i}\equiv1\bmod q^{-1}\Z[[q^{-1}]]$.
Equations \eqref{wick} and \eqref{isom} express this norm in terms
of chord matchings. In \S\ref{moments} we compare it with the norm
of an invariant linear form. We also use invariant linear forms
to define a basis of $\Hom_{\mathbf{U}}(T_1,T_2)$
(\cref{hombasis}).

\subsection{Quantum group}
Let $A=(a_{ij})_{i,j\in I}$ be a simply laced Cartan matrix of
finite type. Thus $A$ is symmetric and positive definite, with
$a_{ii}=2$ and $a_{ij}\in\{0,-1\}$ for $i\ne j$.
Write $i\sim j$ if $a_{ij}=-1$. For the symmetric pair of type AI,
$I=\{1,\ldots,m-1\}$ and $i\sim j$ if and only if $|i-j|=1$.
We also use the datum of type $D_r$ with the numbering in
\eqref{droots}.

Let $P=\bigoplus_{i\in I}\Z\omega_i$ be the weight lattice with
fundamental weights $\omega_i$ and dual basis $h_i$ of simple coroots.
Put
\[
 \alpha_j=\sum_i a_{ij}\omega_i,\qquad
 Q=\bigoplus_i\Z\alpha_i,\qquad Q^+=\sum_i\N\alpha_i,\qquad
 P^+=\sum_i\N\omega_i .
\]
We write $\lambda\geq\mu$ if $\lambda-\mu\in Q^+$. We normalize the
symmetric form by $(\alpha_i,\lambda)=\langle h_i,\lambda\rangle$ and
put $\htg(\sum_i n_i\alpha_i)=\sum_i n_i$. Let $w_0$ be the
longest element of the Weyl group and $\rho$ the half sum of
the positive roots. Then $\htg(\nu)=(\rho,\nu)$ for $\nu\in Q$,
since $(\rho,\alpha_i)=1$.

Let $\A=\Z[q,q^{-1}]$. The bar on $\Q(q)$ is given by
$\overline{f(q)}=f(q^{-1})$. Expansion at $q=\infty$ identifies
$\Q(q)$ with a subfield of $\Q((q^{-1}))$. For a nonzero series
$f=\sum_d a_d q^{-d}$ put $\ord_{q^{-1}}f=\min\{d\mid a_d\ne0\}$
and set $\ord_{q^{-1}}0=+\infty$. We write $f_r\to f$ in
$\Q((q^{-1}))$ if and only if $\ord_{q^{-1}}(f_r-f)\to+\infty$.

For $n\in\Z$ set $[n]_q=(q^n-q^{-n})/(q-q^{-1})$. We write
$[n]_q!=\prod_{a=1}^n[a]_q$ for $n\geq0$, with $[0]_q!=1$. Let $\mathfrak g$ be the complex semisimple Lie algebra with
Cartan matrix $A$. The quantum group $\mathbf{U}=U_q(\mathfrak g)$
over $\Q(q)$ is generated by
$E_i,F_i,K_i^{\pm1}$ for $i\in I$. The $K_i$ commute, and
\[
 K_iE_jK_i^{-1}=q^{a_{ij}}E_j,\quad
 K_iF_jK_i^{-1}=q^{-a_{ij}}F_j,\quad
 E_iF_j-F_jE_i=\delta_{ij}\frac{K_i-K_i^{-1}}{q-q^{-1}} .
\]
Put $F_i^{(n)}=F_i^n/[n]_q!$ and $E_i^{(n)}=E_i^n/[n]_q!$.
For $i\ne j$ the remaining relations are
$\sum_{a+b=1-a_{ij}}(-1)^a F_i^{(a)}F_jF_i^{(b)}=0$
and the analogous relations for the $E_i$. Let $\mathbf{U}^-$ and
$\mathbf{U}^+$ denote the subalgebras generated by the $F_i$ and the
$E_i$, respectively. The bar involution $\psi$ of $\mathbf{U}$
fixes $E_i,F_i$ and sends $K_i,q$ to $K_i^{-1},q^{-1}$.
We use the coproduct
\begin{equation}\label{cop}
 \begin{aligned}
 \Delta (F_i)&=F_i\otimes K_i^{-1}+1\otimes F_i,&
 \Delta (K_i)&=K_i\otimes K_i,\\
 \Delta (E_i)&=E_i\otimes1+K_i\otimes E_i .
 \end{aligned}
\end{equation}
The counit $\varepsilon$ takes $K_i$ to $1$ and $E_i,F_i$ to $0$.

In the modified form $\dot{\mathbf{U}}$ the mutually orthogonal
idempotents $1_\lambda$ for $\lambda\in P$ satisfy
$K_i1_\lambda=q^{\langle h_i,\lambda\rangle}1_\lambda$,
$F_i1_\lambda=1_{\lambda-\alpha_i}F_i$ and
$E_i1_\lambda=1_{\lambda+\alpha_i}E_i$. Its integral form is generated
over $\A$ by $E_i^{(n)}1_\lambda,F_i^{(n)}1_\lambda$.

All $\mathbf{U}$-modules considered here are direct sums of weight
spaces. On the weight space of weight $\lambda$ each $K_i$ acts by
$q^{\langle h_i,\lambda\rangle}$. For $\lambda\in P^+$ let
$L(\lambda)$ be the simple integrable $\mathbf{U}$-module of highest
weight $\lambda$, with highest weight vector $v_\lambda$. Thus
$E_iv_\lambda=0$ for all $i$, and $L(\lambda)=\mathbf{U}^-v_\lambda$.
Write $\mathbf1=L(0)$ for the trivial module. The bar on $L(\lambda)$
is given by
\[
   \Psi_{L(\lambda)}(xv_\lambda)=\psi(x)v_\lambda
                 \qquad (x\in\mathbf{U}^-).
\]
Indeed, the highest weight presentation \cite[\S3.5]{Lu} gives
\begin{equation}\label{highestkernel}
 \ker\bigl(\mathbf{U}^-\longrightarrow L(\lambda),\
             x\longmapsto xv_\lambda\bigr)
   =\sum_{i\in I}\mathbf{U}^-F_i^{(\langle h_i,\lambda\rangle+1)} .
\end{equation}
Each of these divided powers is fixed by $\psi$, so the bar is
well defined. Since $\psi$ preserves the highest weight relations,
$\Psi_{L(\lambda)}(uv)=\psi(u)\Psi_{L(\lambda)}(v)$ for
$u\in\mathbf{U}$ and $v\in L(\lambda)$.

\subsection{The coideal subalgebra}\label{splitbar}
Put
\[
 D_i=q^{-1}E_iK_i^{-1},\qquad B_i=F_i+D_i.
\]
Since $K_i^{-1}F_j=q^{a_{ij}}F_jK_i^{-1}$, the commutator
relation for $E_i,F_j$ gives
\begin{equation}\label{DF}
 D_iF_j=q^{a_{ij}}F_jD_i+\delta_{ij}\frac{1-K_i^{-2}}{1-q^{-2}}.
\end{equation}

Let $\mathbf{U}^{\mathrm{i}}$ be the subalgebra generated by the
$B_i$. By \eqref{cop} it is a right coideal subalgebra. The
coproduct of $\mathbf{U}$ restricts to the right coaction
\begin{equation}\label{coact}
 \Delta^\mathrm{i}\colon\mathbf{U}^{\mathrm{i}}\longrightarrow
 \mathbf{U}^{\mathrm{i}}\otimes\mathbf{U},\qquad
 B_i\longmapsto B_i\otimes K_i^{-1}+1\otimes B_i .
\end{equation}
We call $\mathbf{U}^{\mathrm{i}}$ the $\mathrm{i}$quantum group.
By the Serre presentation \cite{Kolb,CLW,BWW}, its defining
relations are $B_iB_j=B_jB_i$ for $a_{ij}=0$ and
\begin{equation}\label{rel}
 B_i^2B_j-[2]_q B_i B_j B_i+B_jB_i^2=B_j\qquad(a_{ij}=-1).
\end{equation}
These relations are invariant under $q\mapsto q^{-1}$ and under
reversal of words. Thus $\mathbf{U}^{\mathrm{i}}$ admits a semilinear
bar involution $\psi_\mathrm{i}$ and a linear antiautomorphism $*$,
both fixing every $B_i$.

On $\mathbf{U}$ the bar $\psi$ satisfies $\psi(B_i)=F_i+qE_iK_i$. The
quasi-$K$-matrix is the unique series
$\Upsilon=\sum_{\nu\in Q^+}\Upsilon_\nu$ with
$\Upsilon_\nu\in\mathbf{U}^+_\nu$ and $\Upsilon_0=1$ such that
\begin{equation}\label{quasiK}
 \psi_\mathrm{i}(x)\Upsilon=\Upsilon\psi(x)
                      \qquad (x\in\mathbf{U}^{\mathrm{i}}).
\end{equation}
For existence and uniqueness, see \cite[Theorem~6.10]{BK19} and
\cite[Theorem~3.8]{BW}.
Since the weights of $L(\lambda)$ lie in $\lambda-Q^+$, only
finitely many $\Upsilon_\nu$ act nontrivially on any given vector.
On restriction to $\mathbf{U}^{\mathrm{i}}$, the $\mathrm{i}$bar
of $L(\lambda)$ is
\[
 \Psi^\mathrm{i}_{L(\lambda)}=\Upsilon\Psi_{L(\lambda)}.
\]
It is an involution by \cite[Proposition~6.5]{BW}. Equation
\eqref{quasiK} gives
$\Psi^\mathrm{i}_{L(\lambda)}(xv)=
\psi_\mathrm{i}(x)\Psi^\mathrm{i}_{L(\lambda)}(v)$.
For a tensor product $T$ of highest weight modules, the
$\mathrm{i}$bar is $\Psi^\mathrm{i}_T=\Upsilon\Psi_T$, where
$\Psi_T$ is the tensor product bar defined by \eqref{tensorbar}.

For a word $w=i_1\cdots i_l$ in $I$ put
\[
 B_w=B_{i_1}\cdots B_{i_l},\quad F_w=F_{i_1}\cdots F_{i_l},
 \quad |w|=\sum_{a=1}^l\alpha_{i_a},\quad \ell(w)=l.
\]
The defining relations of $\mathbf{U}^{\mathrm{i}}$ preserve the
content $|w|$ modulo $2Q$. Thus $\deg B_w=|w|\bmod 2Q$ defines a
$Q/2Q$-grading. Identify $Q/2Q$ with $(\Z/2\Z)^I$ in the basis of
simple roots. Put $X_\mathrm{i}=P/2P$. The inclusion $Q\subset P$ induces
\[
   \alpha\colon Q/2Q\longrightarrow X_\mathrm{i},\qquad
   d\longmapsto\sum_i d_i\alpha_i\bmod 2P .
\]
It need not be injective, since $\alpha_1=2\omega_1$ in type $A_1$.

We define the modified $\mathrm{i}$quantum group by
\begin{equation}\label{modifiedspace}
                \U=\bigoplus_{\zeta\in X_\mathrm{i}}\mathbf{U}^{\mathrm{i}}1_\zeta .
\end{equation}
For $x,y\in\mathbf{U}^{\mathrm{i}}$, with $y$ homogeneous of degree $d\in Q/2Q$,
the multiplication is
\[
 (x1_\xi)(y1_\zeta)=
 \begin{cases}
 xy1_\zeta&\text{if }\xi=\zeta-\alpha(d)\text{ in }P/2P,\\
 0&\text{otherwise}.
 \end{cases}
\]
So $y1_\zeta$ has right idempotent $1_\zeta$ and left
idempotent $1_{\zeta-\alpha(d)}$. We call two such elements composable if the
right idempotent of the first equals the left idempotent of the second.
The bar $\psi_\mathrm{i}$ fixes every $1_\zeta$.

For $\lambda\in P$ write $\bar\lambda$ for its class in $X_\mathrm{i}$.
On a $\mathbf{U}$-module, $1_\zeta$ projects onto the sum of the
weight spaces indexed by $\lambda$ with $\bar\lambda=\zeta$. This action
respects the multiplication since the two terms of $B_i$ shift the
weight by $-\alpha_i$ and $\alpha_i$, respectively, and these shifts
coincide modulo $2P$.

Fix $i\in I$ and $\zeta\in X_\mathrm{i}$. For $n\geq0$ let
$e,p\in\{0,1\}$ be the residues of $n$ and $\langle h_i,\zeta\rangle$
modulo two, respectively. The rank one formulas of Berman and Wang
\cite[Theorems~2.10 and~3.6]{BeW} give the $\mathrm{i}$divided
powers associated with $i$ in the form \cite[(3.8)]{BWW}
\begin{equation}\label{splitpower}
 B_i^{(n)}1_\zeta=
 \frac{B_i^e}{[n]_q!}
 \prod_{\substack{e\leq k<n\\ k\equiv p\ (2)}}
       \bigl(B_i^2-[k]_q^2\bigr)1_\zeta .
\end{equation}
As $i$, $n$ and $\zeta$ vary, these elements generate the integral
form $\,{}_{\A}\U$ over $\A$ by \cite[Corollary~7.5]{BW}.
For the $\mathrm{i}$canonical basis of $\U$ in arbitrary rank,
see \cref{idef}.

\subsection{The canonical basis}\label{negative}
Via Lusztig's isomorphism $\mathbf{f}\to\mathbf{U}^-$,
$\theta_i\mapsto F_i$, the component of degree $\nu$ in $\mathbf{f}$
is the weight space of weight $-\nu$ in $\mathbf{U}^-$.
In the normalization of \cite[(5.21)--(5.25)]{BWW}, the
$\Q(q)$-linear operator ${}_iR$ on $\mathbf{U}^-$ is determined by
\begin{equation}\label{skew}
 {}_iR(1)=0,\qquad
 {}_iR(F_j y)=q^{a_{ij}}F_j\,{}_iR(y)+\delta_{ij}\frac{y}{1-q^{-2}} .
\end{equation}
Lusztig's symmetric bilinear form on $\mathbf{U}^-$ is characterized by
$(1,1)=1$ and $(F_i x,y)=(x,{}_iR(y))$. Distinct weight spaces are
orthogonal.

For $z\in\ker {}_iR$ and $n>0$, induction in \eqref{skew} gives
\[
 {}_iR(F_i^{(n)}z)=\frac{q^{n-1}}{1-q^{-2}}F_i^{(n-1)}z .
\]
Taking $z=1$ and using adjointness gives
\begin{equation}\label{divnorm}
 (F_i^{(n)},F_i^{(n)})
 =\frac{q^{n-1}}{(1-q^{-2})[n]_q}(F_i^{(n-1)},F_i^{(n-1)})
 =\prod_{j=1}^n(1-q^{-2j})^{-1}\qquad(n\geq1).
\end{equation}

For each $i$ there is a unique finite decomposition of $x\in\mathbf{U}^-$
\[
 x=\sum_{n\geq0}F_i^{(n)}x_n,\qquad {}_iR(x_n)=0 .
\]
Indeed, ${}_iR$ lowers the height by one and is therefore locally
nilpotent. If $x\ne0$ and $N$ is maximal with ${}_iR^N(x)\ne0$,
the formula for ${}_iR(F_i^{(n)}z)$ forces
${}_iR^N(x)=q^{\binom N2}(1-q^{-2})^{-N}x_N$, which determines
$x_N$. Subtracting $F_i^{(N)}x_N$ reduces the assertion to smaller $N$.
Kashiwara's crystal operator is given by
$\widetilde f_i x=\sum_{n\geq0}F_i^{(n+1)}x_n$.

Let $\,{}_{\A}\mathbf{U}^-$ be the $\A$-algebra generated by the
$F_i^{(n)}$, and let $\mathcal L$ be the span of the vectors
$\widetilde f_{i_1}\cdots\widetilde f_{i_l}1$ over the ring of
rational functions regular at $q=\infty$. Kashiwara \cite{Kas}
proved that the distinct nonzero residues of these vectors form
a basis of $\mathcal L/q^{-1}\mathcal L$ and that projection
induces an isomorphism (see also
\cite[\S2.2.4, Theorems~2.14 and~2.21]{Ki})
\begin{equation}\label{crystallift}
 \mathcal L\cap\psi(\mathcal L)\cap
  (\Q\otimes_\Z{}_{\A}\mathbf{U}^-)\xrightarrow{\ \sim\ }
                   \mathcal L/q^{-1}\mathcal L .
\end{equation}
The lifts of these basis vectors form Kashiwara's global basis.
By Grojnowski and Lusztig \cite{GL}, it coincides with Lusztig's
canonical basis $\mathbf{B}(\infty)$ of $\mathbf{U}^-$. Here we
replace the parameter of \cite{Ki} by $q^{-1}$, so that
$e_i'=(1-q^{-2})\,{}_iR$ and the two operators have the same
kernel.
We write $|b|=-\wt b=\sum_i |b|_i\alpha_i$ for
$b\in\mathbf{B}(\infty)$. For any specified basis, $[b]$ denotes the
linear functional taking the coefficient of $b$.


For $\lambda\in P^+$ the canonical basis of $L(\lambda)$ is
\begin{equation}\label{simplecb}
 \mathbf{B}(L(\lambda))=\{bv_\lambda\mid b\in\mathbf{B}(\infty),
                                      \ bv_\lambda\ne0\}
\end{equation}
by \cite[Theorem~14.4.11]{Lu}. The nonzero images are distinct
and form an $\A$-basis of $\,{}_\A\mathbf{U}^-v_\lambda$.
In the notation of \cite[Theorems~2.24--2.26]{Ki}, the projection
$x\mapsto xv_\lambda$ preserves the crystal lattices, the bars and
the divided power forms. If the crystal image of $b$ is zero,
then $bv_\lambda$ has zero residue in the balanced intersection
for $L(\lambda)$ and hence vanishes.
For a sequence
$\Lambda=(\lambda_1,\ldots,\lambda_l)$ of dominant weights set
\begin{equation}\label{tensorsequence}
 T_\Lambda=L(\lambda_1)\otimes\cdots\otimes L(\lambda_l),
 \qquad T_\varnothing=\mathbf1 .
\end{equation}
For $T=T_\Lambda$ put
\[
 \mathcal I(T)=\{(b_1,\ldots,b_l)\in\mathbf{B}(\infty)^l
           \mid b_jv_{\lambda_j}\ne0\text{ for }1\leq j\leq l\}.
\]
The tuple $b=(b_1,\ldots,b_l)\in\mathcal I(T)$ labels the pure tensor
$e_b=b_1v_{\lambda_1}\otimes\cdots\otimes b_lv_{\lambda_l}$.
For $T=\mathbf1$ the empty tuple labels $1$. Define the lattice
$\mathcal L_T$ and the symmetric $\Q(q)$-bilinear form
$(\, ,\,)_\otimes$ on $T$ by
\begin{equation}\label{purelattice}
 \mathcal L_T=\bigoplus_{b\in\mathcal I(T)}\Z[q^{-1}]e_b,\qquad
 (e_b,e_c)_\otimes=\delta_{bc}\qquad (b,c\in\mathcal I(T)).
\end{equation}

Let $\Theta$ be the quasi-$R$-matrix of \cite[Theorem~4.1.2]{Lu}.
Its constant term is $1$ and its homogeneous terms lie in
$\mathbf{U}^-_{-\nu}\otimes\mathbf{U}^+_\nu$, $\nu\in Q^+$. It satisfies
\begin{equation}\label{quasiR}
 \Delta(u)\Theta=\Theta(\psi\otimes\psi)\Delta(\psi(u))
                                     \qquad(u\in\mathbf{U}).
\end{equation}
For $T=T_1\otimes T_2$ the tensor product bar is defined recursively by
\begin{equation}\label{tensorbar}
 \Psi_T=\Theta(\Psi_{T_1}\otimes\Psi_{T_2}).
\end{equation}
The sum is finite on each tensor since the weights of $T_2$
are bounded above. By \cite[Theorems~2.7 and~2.9]{BWT}, the
canonical basis $\mathbf{B}(T)=\{v_b\mid b\in\mathcal I(T)\}$
is characterized by
\begin{equation}\label{tensorcong}
  \Psi_T v_b=v_b,\qquad
  v_b\equiv e_b\pmod{q^{-1}\mathcal L_T}
                 \qquad(b\in\mathcal I(T)).
\end{equation}
On each weight space the transition matrix is unitriangular, so
the $v_b$ form a $\Z[q^{-1}]$-basis of $\mathcal L_T$. In the case
of two factors every correction to $e_b$ strictly lowers the weight
of the first factor and raises that of the second.

For $a\in\mathcal I(T)$ and $u$ in Lusztig's canonical basis
of $\dot{\mathbf{U}}$ \cite[Theorem~25.2.1]{Lu}, we have
\[
 v_a-e_a\in\sum_{d\ne a}q^{-1}\N[q^{-1}]e_d,\qquad
 uv_a\in\sum_{d\in\mathcal I(T)}\N[q,q^{-1}]v_d .
\]
Both inclusions are stated in \cite[Theorem~2.12(2)--(3)]{BWT},
where the finite type case is attributed to Webster \cite{Can}.
For $l=2$, Fang and Lan proved the first inclusion by restriction
of Lusztig sheaves \cite[Corollary~5.9]{FL} and by a framed
construction \cite[Corollary~4.8]{FLF}. They also proved positivity
for the actions of $E_i$ and $F_i$ \cite[Theorem~4.12]{FLF}.
For arbitrary $l$ both inclusions follow from Fang and He
\cite[Theorem~7.4]{FH} applied to our symmetric Cartan datum
with no lowest weight modules.

\subsection{The \texorpdfstring{$\mathrm{i}$}{i}canonical basis}

\begin{prop}[{\cite[Theorem~6.12]{BW}}]\label{modulebasis}
For each canonical basis vector $bv_\lambda$ of $L(\lambda)$
there is a unique $\Psi^\mathrm{i}_{L(\lambda)}$-fixed vector
$(bv_\lambda)^{\mathrm{i}}$ in
\begin{equation}\label{liftvector}
 bv_\lambda+
 \sum_{\substack{c\in\mathbf{B}(\infty),\ cv_\lambda\ne0\\
                  |b|-|c|\in Q^+\setminus\{0\}}}
          q^{-1}\Z[q^{-1}]\,cv_\lambda .
\end{equation}
These vectors form the $\mathrm{i}$canonical basis of $L(\lambda)$
and an $\A$-basis of its integral form
$\,{}_{\A}\mathbf{U}^-v_\lambda$.
\end{prop}
\begin{proof}
The involution $\Psi_{L(\lambda)}$ fixes $\mathbf{B}(L(\lambda))$
pointwise, and $\Upsilon$ preserves its $\A$-span by
\cite[Corollary~6.7]{BW}.
Thus $\Psi^\mathrm{i}_{L(\lambda)}$ preserves the integral form.
The weights are bounded above by $\lambda$, so
\cite[Theorem~6.12(1)--(2)]{BW} applies. The strict inequality of
weights there is exactly the condition
$\wt(cv_\lambda)-\wt(bv_\lambda)=|b|-|c|\in Q^+\setminus\{0\}$
in \eqref{liftvector}.
\end{proof}

\begin{defin}[{\cite[Theorem~7.2]{BW}, \cite[Theorem~3.2.7]{Wata}}]\label{idef}
For $b\in\mathbf{B}(\infty)$ and $\zeta\in X_\mathrm{i}=P/2P$,
let $C_b1_\zeta$ be the unique element of $\U1_\zeta$ satisfying
\begin{equation}\label{stablelift}
       (C_b1_\zeta)v_\lambda=(bv_\lambda)^{\mathrm{i}}
\end{equation}
for all sufficiently dominant $\lambda\in P^+$ with
$\bar\lambda=\zeta$. Here each $\langle h_i,\lambda\rangle$
is required to be sufficiently large, depending on $b$ and $\zeta$.
The \emph{$\mathrm{i}$canonical basis} of $\U$ is
\[
 \dot{\mathbf{B}}^\mathrm{i}
   =\{C_b1_\zeta\mid b\in\mathbf{B}(\infty),\ \zeta\in X_\mathrm{i}\}.
\]
\end{defin}

By \cite[Theorem~7.2(2)--(3)]{BW}, these elements are fixed by
$\psi_\mathrm{i}$ and form an $\A$-basis of $\,{}_\A\U$.
The element $C_b\in\mathbf{U}^{\mathrm{i}}$ may depend on $\zeta$.

\begin{eg}
Fix $i\in I$. The same label $F_i^{(2)}$ gives
\[
 C_{F_i^{(2)}}1_0=\frac{B_i^2}{[2]_q}1_0,\qquad
 C_{F_i^{(2)}}1_{\bar\omega_i}
       =\frac{B_i^2-1}{[2]_q}1_{\bar\omega_i}.
\]
More generally, let $p\in\{0,1\}$ be the residue of
$\langle h_i,\zeta\rangle$ modulo two. By \eqref{splitpower},
$B_i^{(2)}1_\zeta=(B_i^2-p)1_\zeta/[2]_q$. The equality
$C_{F_i^{(2)}}1_\zeta=B_i^{(2)}1_\zeta$ is proved in
\cref{rankonenorm}.
\end{eg}

\subsection{The bilinear form}
For a word $w=i_1\cdots i_l$ in $I$, place the positions
$1,\ldots,l$ clockwise on a circle and label position $a$ by
$i_a$. A matching $\pi$ of $w$ is a partition of the positions
into pairs $\{a,b\}$ with $i_a=i_b$. Join each pair by a chord
$u$ of color $c(u)=i_a$. Write $|\pi|$ for the number of chords
and $\operatorname{Cr}(\pi)$ for the set of unordered pairs of
chords with alternating endpoints. Put
\begin{equation}\label{wick}
 W(B_w)=\sum_{\pi}\frac{1}{(1-q^{-2})^{|\pi|}}
       \prod_{\{u,v\}\in\operatorname{Cr}(\pi)} q^{a_{c(u)c(v)}} .
\end{equation}
The empty matching contributes one. If $w$ admits no matching,
the sum is zero. For $i\sim j$ each of the words $iijj,ijij,ijji$
has a unique matching. Only the middle one has a crossing.
\[
\begin{tikzpicture}[scale=.95,baseline=-.4ex]
  \foreach \x/\b/\c/\d/\e/\value in
    {0/i/i/j/j/{1},4/i/j/i/j/{q^{-1}},8/i/j/j/i/{1}}{
    \begin{scope}[xshift=\x cm]
      \draw[gray!65] (0,0) circle (0.88);
      \foreach \a/\lab in {135/\b,45/\c,-45/\d,-135/\e}{
        \fill (\a:.88) circle (1.6pt);
        \node at (\a:1.22) {$\lab$};
      }
      \node at (0,-1.72) {$\displaystyle\frac{\value}{(1-q^{-2})^2}$};
    \end{scope}
  }
  \foreach \x/\a/\b/\c in {0/45/-45/-135,4/-45/45/-135,8/-135/45/-45}{
    \begin{scope}[xshift=\x cm]
      \draw[thick,linkblue] (135:.88)--(\a:.88);
      \draw[thick,linkred] (\b:.88)--(\c:.88);
    \end{scope}
  }
\end{tikzpicture}
\]
The letters are read clockwise from the upper left. The entries
below the diagrams are the values of $W$.

For $x,y\in\mathbf{U}^{\mathrm{i}}$, the product $x^*y$ is taken
in $\mathbf{U}^{\mathrm{i}}$. Since $B_i^*=B_i$, we have
$(B_{i_1}\cdots B_{i_l})^*=B_{i_l}\cdots B_{i_1}$. For instance, if $x=y=B_jB_i$,
then $x^*y=B_iB_jB_jB_i$.

Fix $\zeta\in X_\mathrm{i}$. Equip $\U1_\zeta$ with the bilinear
form $(\, ,\,)_\mathrm{i}$ of Bao and Wang \cite{BWfinite,BW} and
$\mathbf{U}^-$ with Lusztig's form. Consider the recursion
\begin{equation}\label{j}
 \jmath(1_\zeta)=1,\qquad
 \jmath(B_i x)=(F_i+{}_iR)\jmath(x).
\end{equation}

\begin{prop}\label{form}
Equation \eqref{j} defines an isometric isomorphism
$\jmath\colon\U1_\zeta\to\mathbf{U}^-$, and \eqref{wick} defines
a trace on $\mathbf{U}^{\mathrm{i}}$. For $x,y\in\mathbf{U}^{\mathrm{i}}$
and $b,c\in\mathbf{B}(\infty)$,
\begin{align}
 (x1_\zeta,y1_\zeta)_\mathrm{i} &= W(x^*y),\label{isom}\\
 (C_b1_\zeta,C_c1_\zeta)_\mathrm{i} &\in \delta_{bc}+q^{-1}\Z[[q^{-1}]].\label{an}
\end{align}
\end{prop}
\begin{proof}
Equip $L(\lambda)$ and $L(\mu)$ with their normalized highest
weight forms, for which $F_i$ is adjoint to $D_i$ and $K_i$ is
self-adjoint. By \eqref{cop}, the adjoint of $\Delta(F_i)$ is
$\Delta(D_i)=D_i\otimes K_i^{-1}+1\otimes D_i$. Since
$v_\lambda\otimes v_\mu$ has norm one, the product form restricts
to the normalized highest weight form on $L(\lambda+\mu)$.
Thus the limit of the pairings of $x(v_\lambda\otimes v_\mu)$
and $y(v_\lambda\otimes v_\mu)$ defining the form in
\cite[\S7.2]{BW}, as $\lambda,\mu$ tend to infinity with
$\overline{\lambda+\mu}=\zeta$, agrees with \cite[(5.32)]{BWW}.

In the notation of \cite[(3.2)--(3.7)]{BWW}, the exponent
$\varsigma_i$ is $-1$ and $\tau=\id$, so
$\kappa_i=(h_i-h_{\tau i})(\widehat\kappa)=0$.
Consequently $q^{1+\varsigma_i-\kappa_i}=1$ for both parities.
The isometry \eqref{j} follows from
\cite[(5.23), (5.25) and Theorem~5.12]{BWW}. Since each
$F_i+{}_iR$ is self-adjoint, moving the factors of a word $x$
to the second argument reverses their order. By linearity,
\[
 (x1_\zeta,y1_\zeta)_\mathrm{i}
   =(\jmath(x1_\zeta),\jmath(y1_\zeta))
   =(1,\jmath(x^*y1_\zeta)).
\]
The last expression is the constant term of $\jmath(x^*y1_\zeta)$.
By \eqref{skew},
\[
 {}_iR(F_{j_1}\cdots F_{j_l})=
 \frac{1}{1-q^{-2}}\sum_{k:\,j_k=i} q^{\sum_{a<k}a_{ij_a}}\,
       F_{j_1}\cdots\widehat{F_{j_k}}\cdots F_{j_l},
\]
where the hat denotes omission. Apply \eqref{j} to a word from
right to left. Multiplication by $F_i$ adds an unpaired position,
whereas ${}_iR$ pairs the current position with an unpaired
position of color $i$. The terms of degree zero are those in which
all positions are paired. Each pair contributes
$(1-q^{-2})^{-1}$. When $j_k$ is removed, each still unpaired $j_a$ with
$a<k$ must be paired with a position to the left of the current
one. Its chord therefore crosses the chord just drawn and
contributes $q^{a_{ij_a}}$. Every crossing is counted once,
when the first of its two chords is completed.

We obtain $W(B_w)=(1,\jmath(B_w1_\zeta))$, proving that \eqref{wick}
is well defined and giving \eqref{isom}. This is the split
simply laced case of \cite[Theorem~5.13, (5.39)]{BWW}.
Rotation of the circle preserves the crossings and their colors,
whence $W(xy)=W(yx)$.

By \cite[Theorem~7.6]{BW} the difference in \eqref{an} belongs to
$q^{-1}\Q[[q^{-1}]]$. Each $[n]_q!$ is a power of $q$ times a
polynomial in $q^{-1}$ with constant coefficient one. By
\eqref{splitpower}, every integral element is a linear combination
of words with coefficients in $\Z((q^{-1}))$. Since
$W(B_w)\in\Z((q^{-1}))$ by \eqref{wick}, the pairing in
\eqref{an} also belongs to $\Z((q^{-1}))$. This gives the stated
integral congruence.
\end{proof}

\subsection{Leading terms}

For each $b\in\mathbf{B}(\infty)$ choose an expression for $b$ as a
linear combination of $F_w$ of content $|b|$. Denote by $\widehat b$ the
result of replacing $F_w$ by $B_w$ in this expression.

\begin{lem}\label{top}
The elements $\widehat b\,1_\zeta$ form a basis of $\U1_\zeta$, and
\begin{equation}\label{parity}
 C_b1_\zeta=\widehat b\,1_\zeta+
 \sum_{|b|-|c|\in2Q^+\setminus\{0\}} d_{bc} \widehat c\,1_\zeta ,
 \qquad d_{bc}\in\Q(q).
\end{equation}
\end{lem}

\begin{proof}
In the expansion of $\jmath(B_w1_\zeta)$ by \eqref{j}, choosing
$F_i$ at every step gives $F_w$. Each choice of ${}_iR$ in
place of $F_i$ lowers the content by $2\alpha_i$. Thus the
component of $\jmath(\widehat b\,1_\zeta)$ of greatest height
is $b$. Triangularity in height proves the basis assertion.

For $i\in I$ the automorphism of $\mathbf{U}$ changing the signs
of $E_i,F_i$ and fixing the other generators commutes with $\psi$.
Its restriction to $\mathbf{U}^{\mathrm{i}}$ sends $B_i$ to $-B_i$,
fixes $B_j$ for $j\ne i$, and commutes with $\psi_\mathrm{i}$.
By uniqueness in \eqref{quasiK} it fixes $\Upsilon$. On
$\mathbf{U}^+_{\sum_j n_j\alpha_j}$ it acts by $(-1)^{n_i}$.
Thus $\Upsilon_\nu=0$ unless $\nu\in2Q^+$.

The bar $\Psi_{L(\lambda)}$ preserves each weight space.
Hence $\Psi^\mathrm{i}_{L(\lambda)}
=\Upsilon\Psi_{L(\lambda)}$ preserves the sum of the weight
spaces in each class modulo $2Q$. Projection onto the class of
$\lambda-|b|$ therefore commutes with $\Psi^\mathrm{i}_{L(\lambda)}$
and preserves the congruence in \eqref{liftvector}. By uniqueness
in \cref{modulebasis}, all weights of $(bv_{\lambda})^{\mathrm{i}}$
lie in $\lambda-|b|+2Q^+$.

Expand $C_b1_\zeta$ in the basis $\widehat c\,1_\zeta$.
Choose $\lambda$ as in \eqref{stablelift}, sufficiently
dominant that $cv_{\lambda}\ne0$ for all the finitely many
labels in this expansion and for $b$, by \eqref{highestkernel}.
The term of weight $\lambda-|c|$ in
$\widehat c\,v_{\lambda}$ is $cv_{\lambda}$.
All other terms have weights in
$\lambda-|c|+(2Q^+\setminus\{0\})$, since replacing $F_i$
by $D_i$ raises the weight by $2\alpha_i$.
The nonzero $cv_{\lambda}$ are linearly independent.
Comparing first the terms with maximal $\htg(|c|)$ in
\eqref{stablelift} gives the coefficient one at $c=b$.
Subtracting this term and repeating in decreasing height gives
\eqref{parity}.
\end{proof}

It follows from \eqref{parity} that $C_b1_\zeta$ is homogeneous
of degree $|b|$ modulo $2Q$. Filter $\U$ by word length.
By \eqref{j}, $\jmath$ maps the span of all $B_w1_\zeta$ of
length at most $n$ onto the sum of the components of
$\mathbf{U}^-$ of height at most $n$. On the associated graded
spaces it sends the class of $B_w1_\zeta$ to $F_w$, and hence
the class of $C_b1_\zeta$ to $b$ by \eqref{parity}. In particular,
\[
 [C_b1_\zeta](B_w1_\zeta)=[b](F_w)\qquad\text{if } |w|=|b| .
\]
Since composable words multiply by concatenation, multiplication
of their classes corresponds to multiplication in $\mathbf{U}^-$.

Let $M$ be a free $\A$-module with a symmetric bilinear form
valued in $\Q((q^{-1}))$. A family $\{x_i\}$ in $M$ is
\emph{almost orthonormal} if
$(x_i,x_j)\in\delta_{ij}+q^{-1}\Z[[q^{-1}]]$.

\begin{lem}\label{rigidity}
Let $\{e_a\}$ be an almost orthonormal basis of $M$.
For any almost orthonormal family $\{x_i\}$ there are distinct
indices $a_i$ such that
\[
     x_i\equiv\pm e_{a_i}\pmod{q^{-1}\bigoplus_a\Z[q^{-1}]e_a} .
\]
If an additive involution $\Psi_M$ of $M$ satisfies
$\Psi_M(fx)=\bar f\Psi_M(x)$ for $f\in\A$, $x\in M$, and fixes
every $e_a$ and $x_i$, then $x_i=\pm e_{a_i}$.
\end{lem}

\begin{proof}
Write $x_i=\sum_a f_a e_a$ and put $d=\min_a\ord_{q^{-1}} f_a$.
The first nonzero term of $(x_i,x_i)$ has order $2d$, since its
coefficient is the sum of the squares of the coefficients of
$q^{-d}$ in the $f_a$. Hence $d=0$. The constant terms of the
$f_a$ are integers whose squares sum to one, so exactly one is
nonzero and equals $\pm1$. The vanishing of the constant term
of $(x_i,x_j)$ for $i\ne j$ gives distinct indices. If
$\Psi_M(e_a)=e_a$ and $\Psi_M(x_i)=x_i$, comparison of coefficients
in $x_i=\Psi_M(x_i)=\sum_a\overline{f_a}e_a$ gives
$f_a\in\Z[q^{-1}]\cap\Z[q]=\Z$.
\end{proof}

For $M={}_\A\U1_\zeta$ with $\Psi_M=\psi_\mathrm{i}|_M$ and
basis $\{C_b1_\zeta\mid b\in\mathbf{B}(\infty)\}$, \eqref{an} and
\cref{rigidity} recover the criterion of Bao and Wang \cite{BWfinite}.
If $x\in M$ satisfies $\psi_\mathrm{i}(x)=x$ and
$(x,x)_\mathrm{i}\in1+q^{-1}\Z[[q^{-1}]]$, then
$x=\pm C_b1_\zeta$ for some $b$.

\begin{eg}\label{rankonenorm}
For $i\in I$ let $p\in\{0,1\}$ be the residue of
$\langle h_i,\zeta\rangle$ modulo two. Of the three matchings of
four occurrences of $i$, one has a crossing. Thus
\eqref{splitpower}, \eqref{wick} and \eqref{isom} give
\[
 (B_i^{(2)}1_\zeta,B_i^{(2)}1_\zeta)_\mathrm{i}
   =\frac{2+q^2-p(1-q^{-4})}{[2]_q^2(1-q^{-2})^2}
   \in 1+q^{-1}\Z[[q^{-1}]] .
\]
Since $B_i^{(2)}1_\zeta$ is integral and fixed by $\psi_\mathrm{i}$,
\cref{rigidity} identifies it up to sign. Its leading term
$F_i^{(2)}$ gives $B_i^{(2)}1_\zeta=C_{F_i^{(2)}}1_\zeta$ by
\cref{top}.

In type $A_1$ take $i=1$. As $\alpha_1=2\omega_1$, the left and right
idempotents of $B_1 1_\zeta=C_{F_1}1_\zeta$ coincide. Consequently
\[
       (B_1 1_\zeta)^2=[2]_q C_{F_1^{(2)}}1_\zeta+p1_\zeta .
\]
\end{eg}

\subsection{Based quotients}\label{invariants}
Let $T,T'$ be tensor products of finite-dimensional simple
$\mathbf{U}$-modules. We write $v_b$ for
the elements of $\mathbf{B}(T)$ and $v'_a$ for those of $\mathbf{B}(T')$.
A $\mathbf{U}$-module homomorphism $g\colon T\to T'$ is a
\emph{based quotient} if there are a subset $D\subseteq\mathcal I(T)$
and a bijection $\sigma\colon D\to\mathcal I(T')$ such that
\[
 g(v_b)=
 \begin{cases}
 v'_{\sigma(b)}& b\in D,\\
 0& b\notin D.
 \end{cases}
\]

Suppose that $g\Psi_T=\Psi_{T'}g$ and
$g(\mathcal L_T)\subseteq\mathcal L_{T'}$. Write
$g(v_b)=\sum_{a\in\mathcal I(T')}g_{ab}v'_a$. Since $\mathbf{B}(T')$
is a $\Z[q^{-1}]$-basis of $\mathcal L_{T'}$, each $g_{ab}$ belongs
to $\Z[q^{-1}]$. Applying $\Psi_{T'}$ gives
$\overline{g_{ab}}=g_{ab}$, whence $g_{ab}\in\Z[q^{-1}]\cap\Z[q]=\Z$.
By \eqref{tensorcong} these integers are determined by
\begin{equation}\label{quotienttest}
 g(e_b)\equiv\sum_{a\in\mathcal I(T')}g_{ab}e'_a
                      \pmod{q^{-1}\mathcal L_{T'}}.
\end{equation}

Let $g_i\colon T_i\to T'_i$ be based quotients with bijections
$\sigma_i\colon D_i\to\mathcal I(T'_i)$ for $i=1,2$.
Each $g_i$ preserves the lattices and satisfies
$g_i\Psi_{T_i}=\Psi_{T'_i}g_i$. Since $g_1$ and $g_2$ are
$\mathbf{U}$-linear, $g_1\otimes g_2$ commutes with each homogeneous
term of the quasi-$R$-matrix $\Theta$. Thus \eqref{tensorbar} gives
\[
 \begin{aligned}
 (g_1\otimes g_2)\Psi_{T_1\otimes T_2}
 &=(g_1\otimes g_2)\Theta(\Psi_{T_1}\otimes\Psi_{T_2})\\
 &=\Theta(\Psi_{T'_1}\otimes\Psi_{T'_2})(g_1\otimes g_2)
  =\Psi_{T'_1\otimes T'_2}(g_1\otimes g_2).
 \end{aligned}
\]
Moreover, $g_1\otimes g_2$ preserves the lattices since
$\mathcal L_{T_1\otimes T_2}=\mathcal L_{T_1}\otimes_{\Z[q^{-1}]}
\mathcal L_{T_2}$. Identify $\mathcal I(T_1\otimes T_2)$ with
$\mathcal I(T_1)\times\mathcal I(T_2)$ by concatenation.
The congruence $v_{(b_1,b_2)}\equiv v_{b_1}\otimes v_{b_2}$
modulo $q^{-1}\mathcal L_{T_1\otimes T_2}$ determines the matrix
of $g_1\otimes g_2$ in the canonical bases, since its entries
are integers. Hence
\begin{equation}\label{tensorquotient}
 (g_1\otimes g_2)v_{(b_1,b_2)}=
 \begin{cases}
 v'_{(\sigma_1(b_1),\sigma_2(b_2))}& (b_1,b_2)\in D_1\times D_2,\\
 0&\text{otherwise}.
 \end{cases}
\end{equation}
As $\sigma_1\times\sigma_2$ is bijective onto
$\mathcal I(T'_1\otimes T'_2)$, $g_1\otimes g_2$ is a based quotient.

For $\nu\in P^+$ let $T[\nu]$ be the sum of the simple submodules
of $T$ of highest weight $\nu$. Put
\[
  T_{\rm nt}=\bigoplus_{\nu\in P^+\setminus\{0\}}T[\nu],
             \qquad T_{\rm triv}=T/T_{\rm nt}.
\]
By complete reducibility $T_{\rm triv}$ is the largest trivial
quotient of $T$. Every invariant linear form, that is, every
$\mathbf{U}$-module map $T\to\mathbf1$, factors through this quotient.

Set
\[
 \mathcal I_{\rm triv}(T)=
 \{b\in\mathcal I(T)\mid v_b\notin T_{\rm nt}\}.
\]
For $b\in\mathcal I_{\rm triv}(T)$ define $f_b\colon T\to\Q(q)$ by
$f_b(v_c)=\delta_{bc}$ for all $c\in\mathcal I(T)$.

\begin{lem}\label{trivialquotient}
The sets
\[
 \{v_b+T_{\rm nt}\mid b\in\mathcal I_{\rm triv}(T)\},\qquad
 \{f_b\mid b\in\mathcal I_{\rm triv}(T)\}
\]
are bases of $T_{\rm triv}$ and $\Hom_{\mathbf{U}}(T,\mathbf1)$,
respectively. Each $f_b$ is a based quotient.
\end{lem}

\begin{proof}
By \cite[Proposition~27.1.8]{Lu}, each
$\bigoplus_{\xi\geq\nu}T[\xi]$ is spanned by a subset of the
canonical basis. Summing over nonzero dominant $\nu$ gives
$T_{\rm nt}$, since $0\geq\nu$ would imply
$(\nu,\nu)\leq0$ by dominance, contrary to positive definiteness.
The remaining canonical basis vectors project to a basis of
$T_{\rm triv}$. Each $f_b$ vanishes on $T_{\rm nt}$ and induces
the corresponding dual basis vector on $T_{\rm triv}$. Conversely,
every linear form on the trivial module $T_{\rm triv}$ is invariant.
Pullback thus identifies its dual with
$\Hom_{\mathbf{U}}(T,\mathbf1)$. The formula for $f_b(v_c)$ shows
that $f_b$ is a based quotient.
\end{proof}

For any $V=L(\lambda)$, we set $V^\vee=L(\lambda^\vee)$, where
$\lambda^\vee=-w_0\lambda$. The vector space dual of $V$ with
action $(u f)(v)=f(S(u)v)$, where $S$ is the antipode, is simple
with highest weight $-w_0\lambda$. An identification of $V^\vee$
with this module gives the evaluation and coevaluation
\[
 c_V\colon V^\vee\otimes V\longrightarrow\mathbf1,\qquad
 \widetilde u_V\colon\mathbf1\longrightarrow V\otimes V^\vee .
\]
The pairing $c_V$ is nondegenerate. If $\{v_j\}$ and
$\{v_j^\vee\}$ are dual bases for $c_V$, then
$\widetilde u_V(1)=\sum_j v_j\otimes v_j^\vee$. This tensor
corresponds to $\id_V$ under $V\otimes V^\vee\simeq\End(V)$,
hence is invariant. The two maps satisfy
\begin{equation}\label{triangle}
 \begin{aligned}
  (\id_V\otimes c_V)(\widetilde u_V\otimes\id_V)&=\id_V,\\
  (c_V\otimes\id_{V^\vee})(\id_{V^\vee}\otimes\widetilde u_V)
       &=\id_{V^\vee}.
 \end{aligned}
\end{equation}
These identities determine $\widetilde u_V$ once $c_V$ is fixed.
For a tensor product the dual factors occur in reverse order.
In particular, for $T=V\otimes W$ we have
$T^\vee=W^\vee\otimes V^\vee$ and
\begin{equation}\label{dualproduct}
 \widetilde u_T=(\id_V\otimes\widetilde u_W\otimes\id_{V^\vee})
                  \widetilde u_V,\qquad
 c_T=c_W(\id_{W^\vee}\otimes c_V\otimes\id_W).
\end{equation}

For tensor products $T_1,T_2$ the identities \eqref{triangle} give
an isomorphism
\begin{equation}\label{fx}
 \Hom_{\mathbf{U}}(T_1,T_2)\xrightarrow{\ \sim\ }\Hom_{\mathbf{U}}(T_2^\vee\otimes T_1,\mathbf1),
 \qquad X\longmapsto f_X=c_{T_2}(\id_{T_2^\vee}\otimes X).
\end{equation}

\begin{defin}\label{hombasis}
Let $T=T_2^\vee\otimes T_1$. For $b\in\mathcal I_{\rm triv}(T)$, we set
\[
 X_b=(\id_{T_2}\otimes f_b)(\widetilde u_{T_2}\otimes\id_{T_1})
                       \colon T_1\longrightarrow T_2 .
\]
For the chosen evaluations, the basis of $\Hom_{\mathbf{U}}(T_1,T_2)$
corresponding to that of \cref{trivialquotient} under \eqref{fx} is
\[
 \mathbf{B}(T_1,T_2)=
 \{X_b\mid b\in\mathcal I_{\rm triv}(T_2^\vee\otimes T_1)\}.
\]
\end{defin}

Indeed, \eqref{triangle} gives $f_{X_b}=f_b$ under \eqref{fx}.
Thus every $X\in\Hom_{\mathbf{U}}(T_1,T_2)$ has the expansion
\begin{equation}\label{homexpansion}
        X=\sum_{b\in\mathcal I_{\rm triv}(T)}f_X(v_b)X_b .
\end{equation}
Let $T_3$ be another such tensor product. For module homomorphisms
$Y\colon T_1\to T_2$ and $X\colon T_2\to T_3$,
substituting $Y=(\id_{T_2}\otimes f_Y)(\widetilde u_{T_2}\otimes\id_{T_1})$
in $c_{T_3}(\id_{T_3^\vee}\otimes XY)$ gives
\begin{equation}\label{compose}
 f_{XY}=(f_X\otimes f_Y)
        (\id_{T_3^\vee}\otimes\widetilde u_{T_2}\otimes\id_{T_1}).
\end{equation}
For $X\in\mathbf{B}(T_2,T_3)$ and $Y\in\mathbf{B}(T_1,T_2)$,
$f_X\otimes f_Y$ is a based quotient onto $\mathbf1$ by
\cref{trivialquotient} and \eqref{tensorquotient}. Hence the
coefficient $f_{XY}(v_b)$ in \eqref{homexpansion}, $b\in\mathcal I_{\rm triv}(T_3^\vee\otimes T_1)$,
is a single matrix entry of the iterated coevaluation in
\eqref{compose}.

\section{Composition of module homomorphisms}\label{koszul}

In this section, we prove positivity of composition in the bases
of \cref{hombasis} for tensor products of minuscule modules in
finite types $A$, $D$ and $E$, with the normalization
\eqref{cap} and the substitution $q\mapsto -q$ (\cref{composition}).
By \eqref{compose}, these coefficients are matrix entries of the
coevaluation for the intermediate tensor product, tensored with
identity maps. By \eqref{dualproduct}, this map is a composite
of maps of the form
\begin{equation}\label{coevstep}
 \begin{aligned}
 T_1\otimes T_2&\longrightarrow T_1\otimes V\otimes V^\vee\otimes T_2,\\
 x\otimes y&\longmapsto x\otimes\widetilde u_V(1)\otimes y,
 \end{aligned}
\end{equation}
where $V$ is a simple minuscule module and $T_1,T_2$ are tensor
products of such modules, possibly empty.

For the evaluation in \eqref{cap}, \cref{normalization} identifies
\eqref{coevstep} with $(-q)^H Z_+$, where $H$ and $Z_+$ are
defined in \eqref{minheight} and \eqref{insertmaps}, respectively.
The functor inducing $Z_+$ takes indecomposable projectives to
modules with linear projective resolutions (\cref{simple,linearity}).
Thus every summand in homological degree $j$ has internal shift $j$.
Under $q\mapsto -q$, the factor $(-1)^jq^{-j}$ in
\eqref{extformula} becomes $q^{-j}$ and the scalar $(-q)^H$
becomes $q^H$.

\subsection{Minuscule modules}\label{minuscule}
A dominant weight $\nu$ is \emph{minuscule} if
$\langle\beta^\vee,\nu\rangle\in\{0,1\}$ for every positive root
$\beta$ with coroot $\beta^\vee$. We call $L(\nu)$ minuscule in
this case. In type $D_r$ the highest weights of the two half-spin
modules are minuscule \cite[Table~1]{Geck}.

Let $\nu$ be minuscule. Every weight of $L(\nu)$ is conjugate
to a dominant weight $\mu\leq\nu$ and hence has squared length
at most $(\nu,\nu)$, since
$(\nu,\nu)-(\mu,\mu)=(\nu-\mu,\nu+\mu)\geq0$.
For $\xi$ in the Weyl group orbit of $\nu$ we have
$\langle h_i,\xi\rangle\in\{0,\pm1\}$ and
\[
 (\xi\pm\alpha_i,\xi\pm\alpha_i)
   =(\nu,\nu)+2\pm2\langle h_i,\xi\rangle.
\]
Thus $\xi\pm\alpha_i$ can be a weight only if it equals $s_i\xi$.
The sum of the weight spaces in this orbit is therefore a submodule
containing the highest weight vector and equals $L(\nu)$.
The simple root strings give Weyl invariance of weight multiplicities,
so each weight has multiplicity one.

Write $\wt(V)$ for the set of weights of $V$. For
$\mu\in\wt(L(\nu))$ let $e_\mu$ be the canonical basis vector of
weight $\mu$. On an $i$-string of length one with highest weight
$\mu$, the string construction gives
$F_i e_\mu=e_{\mu-\alpha_i}$ and $E_i e_{\mu-\alpha_i}=e_\mu$.
If every $L(\lambda_j)$ is minuscule, we may thus label
$e_{\mu_1}\otimes\cdots\otimes e_{\mu_l}$ by its tuple of weights,
so that
\[
 \mathcal I(T_\Lambda)=\wt(L(\lambda_1))\times\cdots\times
                         \wt(L(\lambda_l)).
\]
For $V=L(\lambda)$ minuscule and $\mu\in\wt(V)$ let
$e^\vee_{-\mu}$ be the canonical vector of weight $-\mu$ in
$V^\vee$. Put
\begin{equation}\label{minheight}
 h_\mu=\htg(\mu-w_0\lambda),\qquad
 H=\htg(\lambda-w_0\lambda)=2(\rho,\lambda).
\end{equation}
Here $h_\mu$ is the height above the lowest weight and $H$ its
maximum. The last equality follows from $w_0\rho=-\rho$. For
$\mu,\nu\in\wt(V)$ define $c_V\colon V^\vee\otimes V\to\mathbf1$
and $u_V\colon\mathbf1\to V\otimes V^\vee$ by
\begin{equation}\label{cap}
 \begin{aligned}
 c_V(e^\vee_{-\mu}\otimes e_\nu)
    &=\delta_{\mu\nu}(-q^{-1})^{H-h_\mu},\\
 u_V(1)&=\sum_{\mu\in\wt(V)}(-q^{-1})^{h_\mu}
                 e_\mu\otimes e^\vee_{-\mu}.
 \end{aligned}
\end{equation}
We identify $V^{\vee\vee}$ with $V$ by their weight bases.
The coefficient of $e_{w_0\lambda}\otimes e^\vee_{-w_0\lambda}$
in $u_V(1)$ is one.

\begin{lem}\label{normalization}
The map $c_V$ is a based quotient. We have
$\widetilde u_V=(-q)^H u_V$ and
$(u_V(1),v)_\otimes=c_{V^\vee}(v)$ for $v\in V\otimes V^\vee$.
\end{lem}
\begin{proof}
Put $x_\mu=(-q^{-1})^{h_\mu}$. Since
$h^\vee_{-\mu}=\htg(\lambda-\mu)=H-h_\mu$, we have
$c_{V^\vee}(e_\mu\otimes e^\vee_{-\nu})=\delta_{\mu\nu}x_\mu$.
This gives the transpose identity. On an $i$-string with weights
$\mu,\gamma=\mu-\alpha_i$, the vanishing of $c_{V^\vee}$ on the
images of $E_i$ and $F_i$ reduces by \eqref{cop} to
$x_\mu+q^{-1}x_\gamma=0$. The equations
$E_i u_V(1)=F_i u_V(1)=0$ reduce to $x_\gamma+q x_\mu=0$.
Both hold since $h_\mu=h_\gamma+1$. The torus fixes $u_V(1)$,
and $c_{V^\vee}$ vanishes on every nonzero weight space.

The pairing $c_{V^\vee}$ is nondegenerate, so the space of invariant
linear forms on $V\otimes V^\vee$ is one-dimensional by Schur's lemma.
The invariant forms $c_{V^\vee}$ and
$x\mapsto\overline{c_{V^\vee}(\Psi_{V\otimes V^\vee}x)}$
both take the value one on $e_{w_0\lambda}\otimes e^\vee_{-w_0\lambda}$,
since the first factor is a lowest weight vector and hence every
nonconstant term of $\Theta$ in \eqref{tensorbar} annihilates this
tensor.
Hence $c_{V^\vee}\Psi_{V\otimes V^\vee}=\Psi_{\mathbf1}c_{V^\vee}$,
where $\Psi_{\mathbf1}(a)=\overline a$. By \eqref{cap} the map preserves the lattices in
\eqref{purelattice} and selects just this tensor modulo $q^{-1}$.
It follows from \eqref{quotienttest} that $c_{V^\vee}$ is a
based quotient.
Interchanging $V$ and $V^\vee$ gives the assertion for $c_V$.

On $e_\mu$ the composite $(\id_V\otimes c_V)(u_V\otimes\id_V)$
acts by $(-q^{-1})^{h_\mu}(-q^{-1})^{H-h_\mu}=(-q^{-1})^H$.
The other composite acts by the same scalar on $e^\vee_{-\mu}$.
Rescaling $u_V$ by $(-q)^H$ gives both identities in \eqref{triangle}.
\end{proof}

\subsection{Projectives and simples}

For a sequence $\Lambda=(\lambda_1,\ldots,\lambda_l)$ of minuscule
weights, let $\mathbb{T}^\Lambda$ be Webster's tensor product
algebra over $\C$ \cite[Definitions~4.1--4.8]{Knot}.\footnote{For
$\underline{\boldsymbol{\lambda}}=(\lambda_1,\ldots,\lambda_l)$
Webster writes $T^{\underline{\boldsymbol{\lambda}}}$ for the
algebra and $T^{\underline{\boldsymbol{\lambda}}}_\nu$ for its
weight summand \cite[Definition~4.7]{Knot}. We reserve
$T_\Lambda$ for the tensor product of modules in \eqref{tensorsequence}.}
Its diagrams consist of downward oriented strands in a strip.
The red strands, labeled from left to
right by $\lambda_1,\ldots,\lambda_l$, do not cross one another.
The black strands carry labels in $I$ and may carry dots. At
either boundary, $\mathbf{i}=(i_1,\ldots,i_n)$ lists the black
labels in order and $\kappa(a)$ counts the black strands to the
left of the $a$th red strand. The vertical diagram with this
boundary is Webster's idempotent $e(\mathbf{i},\Lambda,\kappa)$.
The product of two diagrams places the first above the second
if the boundaries agree and is zero otherwise.

The black strands satisfy the quiver Hecke relations
\cite[(2.6a)--(2.6g)]{Knot}. The mixed relations are
\cite[(4.1a)--(4.1c), (4.2)]{Knot}. In particular, crossing a
black strand $i$ past a red strand $\lambda_a$ and back amounts
to placing $\langle h_i,\lambda_a\rangle$ dots on the black strand.
A diagram vanishes if a black strand is leftmost at any regular
horizontal slice. A dot has degree $2$, a black crossing of labels
$i,j$ has degree $-a_{ij}$ and a mixed crossing of labels
$i,\lambda_a$ has degree $\langle h_i,\lambda_a\rangle$.
The weight decomposition of $\mathbb{T}^\Lambda$ is given by
\[
 e(\mathbf{i},\Lambda,\kappa)\in\mathbb{T}^\Lambda_\nu,\qquad
 \nu=\sum_{a=1}^l\lambda_a-\sum_{k=1}^n\alpha_{i_k}.
\]

We use the geometric parameters $Q_{ii}=0$ and
$Q_{ij}(u,v)=(-1)^{\epsilon_{ij}}(u-v)^{-a_{ij}}$ for $i\ne j$,
where $\epsilon_{ij}$ counts the arrows from $i$ to $j$ in a
fixed orientation. Here we read the exponent in \cite[(8.21)]{Can}
as $-a_{ij}$, in accordance with the polynomial degrees in
\cite[\S3]{Can} and the example following (8.21).

Let $\mathcal C_\Lambda$ be the category of finite-dimensional
graded right $\mathbb{T}^\Lambda$-modules with morphisms of degree zero.
Write $[M]$ for the Grothendieck class of $M$, $\sh a$ for the
internal shift and $[j]$ for the cohomological shift, with
\[
 (M\sh a)_n=M_{n-a},\qquad [M\sh a]=q^{-a}[M],\qquad
 \Ext^j(M,N)=\Hom_{D^b(\mathcal C_\Lambda)}(M,N[j]).
\]
In particular $\sh a$ is Webster's $(-a)_{\rm W}$ \cite[\S1]{Knot}.
The classes satisfy $[M]=[M']+[M'']$ for each short exact sequence
$0\to M'\to M\to M''\to0$. We extend scalars from $\A$ to $\Q(q)$.

The category $\mathcal C_\Lambda$ has finite global dimension.
At weight $\nu$, the strata are indexed by tuples
$(\mu_1,\ldots,\mu_l)\in\mathcal I(T_\Lambda)$ with
$\sum_j\mu_j=\nu$. The corresponding stratum is the tensor
product of the weight categories for the pairs $(\lambda_j,\mu_j)$.
Since the $\mu_j$-weight space of $L(\lambda_j)$ has dimension
one, each such category has a single simple up to shift. This simple is projective
by \cite[Proposition~7.2]{Knot}, since $\mu_j$ is extremal.
Thus the strata are semisimple and, upon forgetting the grading,
each weight block is a finite highest weight category
\cite[proof of Proposition~8.3]{Knot}. There are finitely many
blocks. Since the radical is homogeneous, a minimal graded
projective resolution remains minimal upon forgetting the grading.
The ungraded bound on projective dimensions therefore applies to
graded modules as well.

Under the identification of the Grothendieck group with $T_\Lambda$,
the indecomposable projectives $P_b$ in their self-dual gradings
are indexed by $b\in\mathcal I(T_\Lambda)$ and satisfy
$[P_b]=v_b$
\cite[Theorems 5.3, 7.4, 8.7 and Corollary 8.10]{Can}.
The passage from left modules to right modules uses horizontal
reflection $d$ of diagrams, with $m\cdot x=d(x)m$. This equivalence
preserves degrees and strand idempotents
\cite[after Definition 4.4]{Knot}, \cite[\S6, footnote 9]{Can}.

Let $L_b$ be the head of $P_b$ and $I_b$ the injective envelope of $L_b$.
We pass to the graded basic algebra of endomorphisms of
$\bigoplus_b P_b$ in all degrees. Multiplication is composition,
so the algebra acts on the right by precomposition on the graded
Hom spaces from $\bigoplus_b P_b$. A graded projective resolution is \emph{linear} if
its term in homological degree $j$ is generated in internal degree
$j$. A nonnegatively graded algebra with semisimple degree zero
part is Koszul if its simple modules concentrated in degree zero
admit linear projective resolutions.

By \eqref{purelattice}, we have
\[
 \Big(\sum_b x_b e_b,\sum_b y_b e_b\Big)_\otimes
     =\sum_{b\in\mathcal I(T_\Lambda)}x_by_b .
\]

\begin{lem}\label{dualgrading}
We have $(v_b,[L_c])_\otimes=\delta_{bc}$. In the graded basic
algebra the $L_b$ are concentrated in degree zero. Their minimal
projective resolutions are linear in the sense that
\begin{equation}\label{kos}
 \Ext^j(L_b,L_c\sh a)\ne0\quad\Longrightarrow\quad a=j.
\end{equation}
A composition factor $L_c\sh e$ has $e\geq0$ in $P_b$ and
$e\leq0$ in $I_b$.
\end{lem}
\begin{proof}
For $M,N\in\mathcal C_\Lambda$ we have
\begin{equation}\label{euler}
 \sum_{j,a}(-1)^jq^a\dim_\C\Ext^j(M,N\sh a)
      =(\Psi_{T_\Lambda}[M],[N])_\otimes .
\end{equation}
For projectives this follows from the Euler formula after
\cite[Definition~1.4]{Can} and from \cite[Definition~7.2 and
Proposition~7.3, case~(3)]{Can}. Indeed, the normalized form on
each $L(\lambda_j)$ makes distinct weight spaces orthogonal. On a
two-dimensional $i$-string the adjoint $q^{-1}E_iK_i^{-1}$ of
$F_i$ sends $e_{\mu-\alpha_i}$ to $e_\mu$. Hence the canonical
vectors all have the norm of the highest weight vector, namely one.
Finite projective resolutions give \eqref{euler} for all $M,N$.
Taking $M=P_b$, $N=L_c$ gives the first assertion, since $\Psi_{T_\Lambda}v_b=v_b$
and the left hand side is $\delta_{bc}$.

By \cite[Corollary~5.4 and Theorem~5.5]{Kos} the algebra is Koszul.
Write $L_b\sh{s_b}$ for the lifts of the simples in Koszul degree
zero. The exact module duality of \cite[(1.1)]{Can} reverses shifts
and fixes $L_b$. Indeed, by self-duality of $P_c$, evaluating the
dual simple on $P_c\sh a$ gives the dual of the value of $L_b$ on
$P_c\sh{-a}$. This space has dimension one for $c=b$, $a=0$, and
zero otherwise, determining both the simple and its grading.
Thus $\Ext^1(L_b,L_c\sh a)\ne0$ implies
$\Ext^1(L_c,L_b\sh a)\ne0$. Linearity for the Koszul lifts gives
\[
 a=1+s_c-s_b=1+s_b-s_c .
\]
Consequently the shifts agree along each edge of the Ext quiver
and are constant on each block. A common shift leaves \eqref{kos}
unchanged. In the basic algebra determined by the $P_b$, each
$L_b$ lies in degree zero because $\Hom(P_c,L_b\sh a)$ vanishes
unless $b=c$ and $a=0$. The nonnegative grading gives
$e\geq0$ for every composition factor $L_c\sh e$ of $P_b$. Duality takes
$P_b$ to $I_b$ and reverses the inequality.
\end{proof}

\subsection{The coevaluation functor}\label{insertion}

Let $V=L(\lambda)$ be minuscule. Split $\Lambda$ into two
consecutive subsequences and insert $\lambda,\lambda^\vee$
between them to obtain $\Lambda^+$. If $T_1,T_2$ are the tensor
products for the two subsequences, then
\[
 T_\Lambda=T_1\otimes T_2,\qquad
 T_{\Lambda^+}=T_1\otimes V\otimes V^\vee\otimes T_2.
\]
Using the maps of \eqref{cap}, put
\begin{equation}\label{insertmaps}
 \begin{aligned}
 Z&=\id_{T_1}\otimes c_{V^\vee}\otimes\id_{T_2}
                  \colon T_{\Lambda^+}\longrightarrow T_\Lambda,\\
 Z_+&=\id_{T_1}\otimes u_V\otimes\id_{T_2}
                  \colon T_\Lambda\longrightarrow T_{\Lambda^+}.
 \end{aligned}
\end{equation}

In the diagram, read from bottom to top, the arc represents
$\widetilde u_V$ and the vertical strands represent $\id_{T_1},\id_{T_2}$.
\[
 \begin{tikzpicture}[baseline=-.65ex,scale=1.12]
   \foreach \x/\lab in {0/T_1,3/T_2}{
     \draw[thick] (\x,0) node[below] {$\lab$}
          --(\x,1.1) node[above] {$\lab$};
   }
   \draw[linkred,thick] (1,1.1) node[above] {$V$}
       --(1,.76) arc (180:360:.5) --(2,1.1) node[above] {$V^\vee$};
 \end{tikzpicture}
 \qquad\longleftrightarrow\qquad
  x\otimes y\longmapsto
  x\otimes\widetilde u_V(1)\otimes y .
\]

By \cref{normalization} and \eqref{tensorquotient}, $Z$ is a based quotient.
For $b\in\mathcal I(T_\Lambda)$ there is a unique
$\iota(b)\in\mathcal I(T_{\Lambda^+})$ with $Zv_{\iota(b)}=v_b$.
By \eqref{cap} and \eqref{tensorcong}, $\iota(b)$ is obtained by
inserting $w_0\lambda,-w_0\lambda$ between the labels of $T_1$
and $T_2$. In \cref{simple,linearity} and their proofs,
$b$ and $b'$ denote elements of $\mathcal I(T_\Lambda)$ and $c$
denotes an element of $\mathcal I(T_{\Lambda^+})$.

\begin{lem}\label{simple}
There is an exact graded functor
$K\colon\mathcal C_\Lambda\to\mathcal C_{\Lambda^+}$ with
$[K]=Z_+$ and $KL_b\simeq L_{\iota(b)}$.
\end{lem}

\begin{proof}
By \cref{normalization,dualgrading},
\[
 (v_c,Z_+[L_b])_\otimes=(Zv_c,[L_b])_\otimes
                    =\delta_{c,\iota(b)}.
\]
Thus $Z_+[L_b]=[L_{\iota(b)}]$.

For $R=\mathbb{T}^\Lambda$ and $S=\mathbb{T}^{\Lambda^+}$ let
$\,{}_R M_S$ be Webster's coevaluation bimodule
\cite[Definitions~7.14--7.15 and~7.18]{Knot} before
the overall shifts. The diagram for the map \eqref{coevstep}
is read from bottom to top. In the bimodule diagrams the
$\Lambda$ boundary is at the top and the $\Lambda^+$ boundary
at the bottom. An arc joins the two new red ends at the bottom
and carries a vector of the invariant simple at its maximum.
Stacking at the top and bottom gives the left $R$-action and
the right $S$-action, respectively. Since $M$ is projective as
a left $R$-module
\cite[p.~82, following Lemma~7.19]{Knot}, the functor
$K_0\colon\mathcal C_\Lambda\to\mathcal C_{\Lambda^+}$,
$K_0(N)=N\otimes_R M$ is exact.\footnote{With $R,S$ as here,
the displayed formula in \cite[Definition~7.18]{Knot} has
$\otimes_S$. The right $R$-module $N$ and the left $R$-action
on $M$ require $\otimes_R$, as in the proof of
\cite[Lemma~7.19]{Knot}.}
We use the same notation for the functor on the graded basic
algebras under Morita equivalence.

For the sequence $(\lambda,\lambda^\vee)$, the invariant simple
has class $u_V(1)$ in $V\otimes V^\vee$. Indeed, the invariant line
is one-dimensional and the coefficient of
$e_{w_0\lambda}\otimes e^\vee_{-w_0\lambda}$ is one both in
\eqref{cap} and in \cite[Proposition~7.5]{Knot}.
The normalization $\widetilde u_V=(-q)^Hu_V$ and the shifts
in \cite[Definition~7.4]{Knot} change this class by a signed
power of $q$.

Subdivide $\Lambda$ into singletons. In $\Lambda^+$ keep
$(\lambda,\lambda^\vee)$ as one additional block.
By \cite[Proposition~5.6]{Knot} and \cite[Proposition~6.7]{Can},
the standard classes for the two singleton factors of this
block correspond to pure tensors and span its Grothendieck group.
Standardizing first within the block and then between blocks
imposes the same crossing relations as standardizing all the
singletons at once \cite[Definition~5.4]{Knot}. Thus partial
standardization acts on these classes by tensor product.
By exactness \cite[Proposition~5.7]{Knot} the same holds for
the class of the invariant simple. Since coevaluation commutes
with standardization \cite[Lemma~7.19 and proof of Proposition~7.20]{Knot},
for $x\in T_1$ and $y\in T_2$ we obtain
\[
 [K_0](x\otimes y)=\epsilon q^a\,x\otimes u_V(1)\otimes y,
 \qquad \epsilon\in\{1,-1\},\quad a\in\Z.
\]
Only the inserted pair contributes to the shift, so $\epsilon q^a$
is independent of $x$ and $y$.

It follows that $[K_0]=\epsilon q^a Z_+$ and
$[K_0L_b]=\epsilon q^a[L_{\iota(b)}]$. As $K_0L_b$ is a module,
its graded Jordan--H\"older multiplicities are nonnegative.
Hence $\epsilon=1$. Setting $K(N)=K_0(N)\sh a$ gives $[K]=Z_+$
and $[KL_b]=[L_{\iota(b)}]$, whence $KL_b\simeq L_{\iota(b)}$.
\end{proof}

\subsection{Serre duality}

Put $\mathcal B=D^b(\mathcal C_\Lambda)$ and
$\mathcal D=D^b(\mathcal C_{\Lambda^+})$. The exact functor
of \cref{simple} induces $K\colon\mathcal B\to\mathcal D$.
For $\mathcal E=\mathcal B,\mathcal D$ the right Serre functor
$\mathbb S_{\mathcal E}$ is characterized up to isomorphism by
\[
 \Hom_{\mathcal E}(M,N)^*
    \simeq\Hom_{\mathcal E}(N,\mathbb S_{\mathcal E}M)
    \qquad(M,N\in\mathcal E),
\]
naturally in $M,N$, where $*$ denotes the $\C$-linear dual
\cite[(I.1.1) and Lemma~I.1.3(1)]{RV}. Both categories have
finite-dimensional Hom spaces. Since the algebras have finite
global dimension, their bounded derived categories consist of
perfect complexes, for which \cite[Proposition~6.21]{Knot}
gives the Serre functors.

For the inserted module $V=L(\lambda)$, let $H$ be as in
\eqref{minheight}.

\begin{lem}[Relative Serre shift]\label{serre}
For every position of the inserted pair there is an isomorphism
of functors $\mathcal B\to\mathcal D$
\begin{equation}\label{S}
 \mathbb{S}_{\mathcal D}K\simeq K\mathbb{S}_{\mathcal B}\sh{2H}[2H].
\end{equation}
\end{lem}
\begin{proof}
Put $D=\det A$. Since $(\omega_i,\omega_j)=(A^{-1})_{ij}$,
the inner products of weights lie in $\frac1D\Z$. For the braid
and framing functors we allow internal degrees in $\frac1D\Z$
as in \cite[\S7, p.~70]{Knot}. The tensor product algebras are
integrally graded, so every graded module splits as a direct sum
of submodules indexed by the cosets of $\Z$ in $\frac1D\Z$.
The same decomposition holds in the bounded derived categories,
with $\mathcal B$ and $\mathcal D$ as the full summands for the
zero coset. Serre duality holds separately on each summand.
We use the same notation for the functors on the enlarged categories.

Let $\mathcal F_\Lambda$ be the functor of a full positive braid
twist on the strands of $\Lambda$. On the summand of total weight
$\alpha$, \cite[Definition~4.7 and Proposition~6.21]{Knot} give
\[
 \mathbb{S}_{\mathcal B}\simeq
 \mathcal F_\Lambda\Big(\sum_{\nu\in\Lambda}(\nu,\nu)
                               -(\alpha,\alpha)\Big)_{\rm W}.
\]
The same formula holds for $\Lambda^+$. By \cref{simple}, $K$
preserves total weight, since $\iota(b)$ inserts two opposite weights.
As $(\lambda^\vee,\lambda^\vee)=(\lambda,\lambda)$, the internal
shift for $\Lambda^+$ differs from that for $\Lambda$ by
$(2(\lambda,\lambda))_{\rm W}$.

For each color $\nu$ let $R_\nu$ denote the change of framing
of a single strand induced by the rotation giving the full
positive braid twist. This functor is a shift
\cite[Definition~7.12 and \S8.1]{Knot}.
A full rotation of a disk containing the framed strands produces
the full braid twist and twists each framing once. For
$\Lambda=(\lambda_1,\ldots,\lambda_l)$ the corresponding functor
$\mathcal F_\Lambda^{\rm fr}=\mathcal F_\Lambda
R_{\lambda_1}\cdots R_{\lambda_l}$ satisfies
\[
 \mathcal F_{\Lambda^+}^{\rm fr}K\simeq K\mathcal F_\Lambda^{\rm fr}.
\]
Indeed, represent coevaluation by the arc joining the two new
strands in a cylinder, with all other strands vertical. Rotate
each horizontal disk through an angle which increases smoothly
from $0$ to $2\pi$ in a short interval of heights and is constant
elsewhere. Moving the interval from the $\Lambda^+$ side of the
arc to the $\Lambda$ side gives an isotopy relative to the framed
boundary. Framed tangle invariance \cite[\S8.1, Theorem~8.6 and
Lemma~8.7]{Knot} gives the isomorphism, since the overall shift
relating Webster's coevaluation functor to $K$ occurs on both sides.

The shifts on the original strands cancel. Thus the shift of
$\mathbb S_{\mathcal D}K$ relative to $K\mathbb S_{\mathcal B}$ is
\[
 (R_\lambda R_{\lambda^\vee})^{-1}(2(\lambda,\lambda))_{\rm W}.
\]
It depends only on $\lambda$. Take $\Lambda=\varnothing$, so that
$\mathbb S_{\mathcal B}\C=\C$ and $L=K\C$ is the invariant simple
by \cref{simple} and \eqref{cap}. Since $\lambda$ is minuscule,
\cite[Theorem~8.11]{Knot} gives
\[
 \mathbb S_{\mathcal D}L\simeq L(-2H)_{\rm W}[-2H]_{\rm W}.
\]
A nonzero finite-dimensional graded module is isomorphic to
a shift of itself only if both shifts vanish. This determines
the relative shift for every $\Lambda$. In particular the
internal shift is $\sh{2H}$ in our convention. Since $2H\in\Z$
and $K$ preserves integral gradings, the isomorphism restricts to
the original categories $\mathcal B$ and $\mathcal D$.
Writing $[j]$ for the cohomological shift, we obtain by Serre duality
\[
 0\ne\End(L)^*\simeq\Hom_{\mathcal D}(L,L\sh{2H}[j]).
\]
Hence $j=2H$ by \eqref{kos}.
\end{proof}

\subsection{Linearity and positivity}

Recall from \cref{simple} that $[K]=Z_+$.
In the canonical bases of $T_\Lambda$ and $T_{\Lambda^+}$ write
\[
 [KP_b]=Z_+v_b
   =\sum_{c\in\mathcal I(T_{\Lambda^+})}(Z_+)_{cb}(q)v_c
             \qquad(b\in\mathcal I(T_\Lambda)).
\]
Here $P_b\in\mathcal C_\Lambda$ and $P_c$ is the projective cover
of $L_c\in\mathcal C_{\Lambda^+}$.

\begin{prop}\label{linearity}
The minimal graded projective resolution of $KP_b$ is linear
of length $2H$, and
\begin{equation}\label{extformula}
 (Z_+)_{cb}(q)=\sum_{j=0}^{2H}(-1)^jq^{-j}
              \dim_\C\Ext^j(KP_b,L_c\sh j).
\end{equation}
\end{prop}
\begin{proof}
Suppose $\Ext^j(KP_b,L_c\sh a)\ne0$. By \cref{dualgrading,simple},
the composition factors of $KP_b$ are of the form
$L_{\iota(b')}\sh e$ with $e\geq0$. The long exact sequences of
$\Ext$ for a composition series give
$\Ext^j(L_{\iota(b')}\sh e,L_c\sh a)\ne0$ for some $b'$ and
$e\geq0$. Hence $a-j=e\geq0$ by \eqref{kos}.

For the opposite inequality put $d=2H$. The dual of
$\Hom_{\mathcal C_\Lambda}(P_b,-)$ is represented by $I_b$,
as is seen by taking the vector space dual of the component
at the primitive idempotent for $b$ in the basic algebra.
Since $P_b$ is projective and $I_b$ is injective, the same
duality holds on $\mathcal B$, so $\mathbb S_{\mathcal B}P_b
\simeq I_b$. Serre duality and \eqref{S} yield
\[
 \Ext^j(KP_b,L_c\sh a)^*
     \simeq\Hom_{\mathcal D}(L_c,KI_b\sh{d-a}[d-j]).
\]
Since $KI_b$ is a module, $j\leq d$. Its composition factors are
of the form $L_{\iota(b')}\sh e$ with $e\leq0$. The long exact
sequences in the second variable give
$\Ext^{d-j}(L_c,L_{\iota(b')}\sh{d-a+e})\ne0$ for some $b'$
and $e\leq0$. By \eqref{kos}, $d-j=d-a+e$, so $a-j=e\leq0$.
Consequently $a=j$. Taking $a=j=d$ and $c=\iota(b)$ in the
Serre duality isomorphism gives
\[
 \Ext^d(KP_b,L_{\iota(b)}\sh d)^*
       \simeq\Hom_{\mathcal C_{\Lambda^+}}(L_{\iota(b)},KI_b)\ne0 ,
\]
since the exact functor $K$ sends $L_b\hookrightarrow I_b$ to
$L_{\iota(b)}\hookrightarrow KI_b$ by \cref{simple}.

In a minimal projective resolution each differential has image in
the radical of the next term, so applying $\Hom(-,L_c\sh a)$ gives
zero differentials. Thus $P_c\sh a$ occurs in homological degree
$j$ with multiplicity $\dim_\C\Ext^j(KP_b,L_c\sh a)$, which
vanishes unless $a=j$ and $0\leq j\leq2H$. Taking the alternating
sum of the classes and using $[KP_b]=Z_+v_b$ and
$[P_c\sh j]=q^{-j}v_c$ gives
\eqref{extformula}.
\end{proof}

\subsection{The change of parameter}\label{changeparameter}
Applying the field automorphism $\chi\colon\Q(q)\to\Q(q)$,
$f(q)\mapsto f(-q)$, to the matrices of the action and of module
homomorphisms gives $U_{-q}(\mathfrak g)$-modules and homomorphisms
between them.
Write $v^\chi$ for the image of $v\in T$ under the resulting
$\chi$-semilinear map $T\to T^\chi$. Since
$\chi(\overline a)=\overline{\chi(a)}$ for $a\in\Q(q)$, the bar on
$T^\chi$ is $\Psi_{T^\chi}(v^\chi)=(\Psi_T v)^\chi$.
Moreover, $\chi$ preserves $\Z[q^{-1}]$ and $q^{-1}\Z[q^{-1}]$.
It follows from \eqref{tensorcong} that
$\mathbf{B}(T^\chi)=\{v_b^\chi\mid b\in\mathcal I(T)\}$.
Extension of scalars along $\chi$ carries $T_{\rm nt}$ to
$(T^\chi)_{\rm nt}$ and hence transports the bases of
\cref{trivialquotient,hombasis}.
By \cref{normalization} and \eqref{insertmaps}, the coevaluation
is $(-q)^H Z_+$ before applying $\chi$. Since
$\chi((-1)^jq^{-j})=q^{-j}$, \eqref{extformula} gives
\begin{equation}\label{extpositive}
 q^H (Z_+)_{cb}(-q)=
 \sum_{j=0}^{2H}q^{H-j}\dim_\C\Ext^j(KP_b,L_c\sh j)
                       \in\N[q,q^{-1}].
\end{equation}

\begin{eg}\label{aone}
Let $V$ be the fundamental module of type $A_1$, with highest
and lowest vectors $e_+,e_-$. The weight zero vectors in the
canonical basis of $V\otimes V$ are $b_0=e_-\otimes e_+$ and
$b_1=e_+\otimes e_-+q^{-1}b_0$. Indeed, the quasi-$R$-matrix
$\Theta$ fixes $b_0$, and $\Psi_{V\otimes V}$ fixes
$b_1=\Delta(F)(e_+\otimes e_+)$. Both satisfy \eqref{tensorcong}.
By \eqref{cap} and \cref{normalization},
\[
 \widetilde u_V(1)=-(q+q^{-1})b_0+b_1 .
\]
Here $c_V(b_j)=\delta_{0j}$ and $f_{\widetilde u_V}=c_V$
by \eqref{triangle}. So $c_V$ and $\widetilde u_V$ are the
unique elements of $\mathbf{B}(V\otimes V,\mathbf1)$ and
$\mathbf{B}(\mathbf1,V\otimes V)$, respectively. Their composition is
\[
 c_V\widetilde u_V=-(q+q^{-1})\id_{\mathbf1}.
\]
After applying $\chi$, the coevaluation vector is
$(q+q^{-1})b_0^\chi+b_1^\chi$, where $b_0^\chi=b_0$ and
$b_1^\chi=e_+\otimes e_--q^{-1}b_0$. The coefficient of
$\id_{\mathbf1}$ in the composition is now $q+q^{-1}$.
\end{eg}

Let $T_1,T_2,T_3$ be tensor products of minuscule
$U_{-q}(\mathfrak g)$-modules. We write $\mathbf{B}(T_i,T_j)$ for
the basis of $\Hom_{U_{-q}(\mathfrak g)}(T_i,T_j)$ in
\cref{hombasis} with the evaluations $\chi(c_V)$ of \eqref{cap}.

\begin{theo}[Positivity of composition]\label{composition}
For $X\in\mathbf{B}(T_2,T_3)$ and $Y\in\mathbf{B}(T_1,T_2)$,
\[
 XY=\sum_{Z\in\mathbf{B}(T_1,T_3)}a^Z_{X,Y} Z,\qquad
 a^Z_{X,Y}\in\N[q,q^{-1}].
\]
\end{theo}

\begin{proof}
Fix $Z=X_b\in\mathbf{B}(T_1,T_3)$ with
$b\in\mathcal I_{\rm triv}(T_3^\vee\otimes T_1)$. Since $f_Z=f_b$,
\eqref{homexpansion} and \eqref{compose} give
\[
 a^Z_{X,Y}=f_{XY}(v_b)=(f_X\otimes f_Y)
       (\id_{T_3^\vee}\otimes\widetilde u_{T_2}\otimes\id_{T_1})(v_b).
\]
Write $T_2=V_1\otimes\cdots\otimes V_l$. By \eqref{dualproduct},
the middle map is the composite of \eqref{coevstep} for
$V=V_1,\ldots,V_l$ in this order. At step $j$ the vector
$\widetilde u_{V_j}(1)$ lies between the factors $V_{j-1}$
and $V_{j-1}^\vee$ if $j>1$. Each map has entries in
$\N[q,q^{-1}]$ in the canonical bases by \eqref{extpositive}.
Since $f_X\otimes f_Y$ is a based quotient by
\cref{trivialquotient} and \eqref{tensorquotient}, it selects one
canonical basis coordinate. Hence $a^Z_{X,Y}\in\N[q,q^{-1}]$.
\end{proof}

\section{Half-spin modules}\label{spin}

In this section, we realize the generators of
$\mathbf{U}^{\mathrm{i}}\subset U_q(\mathfrak{sl}_m)$ as module
homomorphisms to which \cref{composition} applies.
For $r\geq4$ put
\[
       U_D=U_{-q}(\mathfrak{so}_{2r}).
\]
On the $m$th tensor power of the spin representation of $U_D$,
each $B_i$ acts by $U_D$-module homomorphisms between tensor
products of half-spin modules (\cref{spincolumns,spincommute}).
The integral form $\,{}_\A\U$ preserves the $\A$-span of the
pure tensors $e_{J_1}\otimes\cdots\otimes e_{J_m}$ defined below.
For the action $\rho_r$ of $\U$ and the tensor product bar
involution $\Psi$, we have
$\Psi\rho_r(x)=\rho_r(\psi_\mathrm{i}(x))\Psi$ for $x\in\U$
(\cref{spinprop}).

\subsection{Rows, weights and parity}\label{spinrows}

For $U_D$ we write $E_j,F_j,K_j$ for the generators and $\psi$
for the bar. We use \eqref{cop} with $q$ replaced by $-q$.
In orthonormal coordinates the simple roots are
\begin{equation}\label{droots}
 \alpha_j^D=\epsilon_j-\epsilon_{j+1}\quad(1\leq j<r),\qquad
 \alpha_r^D=\epsilon_{r-1}+\epsilon_r .
\end{equation}
The superscript distinguishes these roots from the simple roots
$\alpha_i$ of type $A_{m-1}$ indexing the $B_i$.

\begin{defin}
For $a\in\Z/2\Z$ let $S^a$ be the half-spin module with weight basis
\[
 S^a=\bigoplus_{\substack{J\subseteq\{1,\ldots,r\}\\ |J|\equiv a\ (2)}}
          \Q(q)e_J,\qquad
 \mu_J=\wt(e_J)=\tfrac12\sum_{k=1}^r\epsilon_k-\sum_{k\in J}\epsilon_k .
\]
Identify $J$ with its indicator string. For $j<r$ the generator
$E_j$ replaces $10$ by $01$ in positions $j,j+1$, and
$E_r$ replaces $11$ by $00$ in the last two positions.
The $F_j$ perform the reverse moves. Each move has
coefficient one and gives zero if the indicated pattern is absent.
The torus acts by $K_j e_J=(-q)^{(\alpha_j^D,\mu_J)}e_J$.
\end{defin}

Put $A_0=\varnothing$ and $A_1=\{r\}$. The Weyl group acts by
permutations and even sign changes, so the orbit of $\mu_{A_a}$
consists of the $\mu_J$ with $|J|\equiv a\pmod 2$. Their pairings
with the roots $\pm\epsilon_j\pm\epsilon_k$ are $0$ or $\pm1$.
Thus $S^a=L(\mu_{A_a})$ is minuscule with highest vector $e_{A_a}$.
Every $e_J$ is obtained from $e_{A_a}$ by successive lowering
moves along simple root strings of length one. These moves have
coefficient one, which is unchanged under $q\mapsto -q$. Thus
$\mathbf{B}(S^a)=\{e_J\mid |J|\equiv a\pmod2\}$ and
$\Psi_{S^a}(\sum_J c_Je_J)=\sum_J\overline{c_J}e_J$.

The exponent in the evaluation \eqref{cap} for $e_J\in S^a$ is
\begin{equation}\label{spinheight}
 h(J)=H-h_{\mu_J}=\htg(\mu_{A_a}-\mu_J)=\sum_{k\in J}(r-k).
\end{equation}
The sum vanishes for $J=A_a$ and increases by one under each
lowering move. Equivalently, $h(J)$ is the height of $-\mu_J$
above the lowest weight of $(S^a)^\vee$.

Put $S=S^0\oplus S^1$. For $\underline{p}=(p_1,\ldots,p_m)\in(\Z/2\Z)^m$
let
\[
 T_{\underline{p}}=S^{p_1}\otimes\cdots\otimes S^{p_m},\qquad
 S^{\otimes m}=\bigoplus_{\underline{p}} T_{\underline{p}} .
\]
Since each weight of $S^a$ has multiplicity one,
\[
 \mathcal I(T_{\underline{p}})=
 \{(J_1,\ldots,J_m)\mid J_a\subseteq\{1,\ldots,r\},\
                   |J_a|\equiv p_a\pmod2\text{ for all }a\}.
\]
For $\mathbf{J}=(J_1,\ldots,J_m)$ in this set the pure tensor
$e_{\mathbf{J}}=e_{J_1}\otimes\cdots\otimes e_{J_m}$ labels
$v_{\mathbf{J}}\in\mathbf{B}(T_{\underline{p}})$ by \eqref{tensorcong}.
Put $\Psi_{\underline{p}}=\Psi_{T_{\underline{p}}}$ and
$\Psi=\bigoplus_{\underline{p}}\Psi_{\underline{p}}$.

Define $\zeta\colon(\Z/2\Z)^m\to X_\mathrm{i}$ on row parities by
$\langle h_i,\zeta(\underline{p})\rangle=p_i-p_{i+1}$ modulo two.
Since the simple coroot pairings identify $P/2P$ with
$(\Z/2\Z)^{m-1}$, each class has exactly two lifts, one for each
choice of $p_1$. Let $\delta_i$ have ones in positions $i,i+1$ and
zeros elsewhere. Taking consecutive differences gives
$\zeta(\underline{p}+\delta_i)=\zeta(\underline{p})-\alpha_i$.

\subsection{\texorpdfstring{$\mathbf{U}^\mathrm{i}$}{U i}-action}

Identify $\mathbf{J}=(J_1,\ldots,J_m)$ with the matrix
$(b_{ak})$ given by $b_{ak}=\mathbf1_{\{k\in J_a\}}$.
Let $\mathbf{J}^{i,k}$ be obtained by exchanging the entries in
rows $i,i+1$ of column $k$. Following Wenzl
\cite{Wen12}, with his parameter replaced by $-q$,
define $\mathsf{C}_i\in\End_{\Q(q)}(S^{\otimes m})$ by
\begin{equation}\label{C}
 \mathsf{C}_i e_{\mathbf{J}}=
 \sum_{\substack{1\leq k\leq r\\ b_{ik}\ne b_{i+1,k}}}
 q^{\sum_{j<k}(b_{ij}-b_{i+1,j})}\,e_{\mathbf{J}^{i,k}} .
\end{equation}
Each exchange changes the parities of rows $i,i+1$, so
$\mathsf{C}_i$ maps $T_{\underline{p}}$ to
$T_{\underline{p}+\delta_i}$. Since the exponent depends
only on columns preceding $k$, the reverse exchange has the same
coefficient, so the matrix of $\mathsf{C}_i$ in
$\{e_{\mathbf{J}}\mid \mathbf{J}\in\mathcal I(T_{\underline{p}}),\
 \underline{p}\in(\Z/2\Z)^m\}$ is symmetric.
For example, if $m=2$,
\[
 \mathsf{C}_1(e_{\{2\}}\otimes e_{\{4\}})
   =e_\varnothing\otimes e_{\{2,4\}}
           +q\,e_{\{2,4\}}\otimes e_\varnothing .
\]
Only column $2$ contributes to the exponent for the exchange in column $4$.

\begin{lem}\label{spincolumns}
The operators $\mathsf{C}_i$ define an action $\rho_r$ of
$\mathbf{U}^{\mathrm{i}}$ on $S^{\otimes m}$ with $B_i$ acting
by $\mathsf{C}_i$. It extends to $\U$ with $1_\zeta$ projecting
onto $\bigoplus_{\zeta(\underline{p})=\zeta}T_{\underline{p}}$,
and $\,{}_\A\U$ preserves the $\A$-span of the $e_{\mathbf{J}}$.
\end{lem}
\begin{proof}
The column action is obtained by restriction from quantum skew
Howe duality (cf. \cite{Abo}). Let $E_i,F_i,K_i$ denote the
generators of $U_q(\mathfrak{sl}_m)$ with coproduct \eqref{cop}.
Fix the column sums
$u_k=\sum_a b_{ak}$. Reading the columns from right to left and
assigning the subset $\{m+1-a\mid b_{ak}=1\}$ to column $k$
identifies the vectors $e_{\mathbf{J}}$ of these column sums
with the subset basis of
\[
 \bigwedge_q^{u_r}\Q(q)^m\otimes\cdots\otimes
 \bigwedge_q^{u_1}\Q(q)^m .
\]
The $u$th exterior power is the minuscule $U_q(\mathfrak{sl}_m)$-module
$L(\omega_u)$ for $0<u<m$ and the trivial module for $u=0,m$.
In positions $j,j+1$ of a subset, $F_j$ sends $10$ to $01$,
$E_j$ sends $01$ to $10$, and $K_j$ acts on $xy$ by $q^{x-y}$.
Hence $B_j$ exchanges unequal entries with coefficient one and
annihilates equal entries.

For $j=m-i$ the two positions correspond to rows $i+1,i$ in
that order. By \eqref{coact}, an exchange in column $k$ acts by
$K_j^{-1}$ in every column $\ell<k$, with eigenvalue
$q^{b_{i\ell}-b_{i+1,\ell}}$. Their product is the coefficient
in \eqref{C}. Pullback along the diagram automorphism $i\mapsto m-i$
therefore gives the action $B_i\mapsto\mathsf{C}_i$.

After pullback the weight $\gamma$ of $e_{\mathbf{J}}$ satisfies
$\langle h_i,\gamma\rangle=|J_{i+1}|-|J_i|$. Its class modulo
$2P$ is $\zeta(\underline{p})$, giving the asserted projection.
For $x1_\zeta\in{}_{\A}\U$ and $\gamma$ lifting $\zeta$, the
element $x1_\gamma$ belongs to the ordinary modified integral
form by \cite[Definition~3.10 and Theorem~7.2]{BW}.
By the quantum binomial formula applied to \eqref{cop},
\[
 \begin{aligned}
 \Delta(F_i^{(n)})&=\sum_{a+b=n}q^{-ab}F_i^{(a)}\otimes K_i^{-a}F_i^{(b)},\\
 \Delta(E_i^{(n)})&=\sum_{a+b=n}q^{ab}E_i^{(a)}K_i^b\otimes E_i^{(b)} .
 \end{aligned}
\]
The subset action on a single column gives $E_i^2=F_i^2=0$,
so only divided powers of orders zero and one can act nontrivially
there. Iterating these identities shows that the ordinary divided
powers preserve the $\A$-span of the subset basis.
\end{proof}

\subsection{Compatibility}

For $m=2$ write $\mathsf{C}=\mathsf{C}_1$, let
$\mathsf{C}_{ab}\colon S^a\otimes S^b\to S^{1-a}\otimes S^{1-b}$
be its restriction, and put $\Psi_{a,b}=\Psi_{S^a\otimes S^b}$. 

\begin{lem}[{\cite[Proposition~5.8]{Spin}}]\label{spincommute}
Each $\mathsf{C}_{ab}$ is a $U_D$-module homomorphism.
\end{lem}
\begin{proof}
In \cite[Notation~5.1]{Spin} take $n=r$ and $Q=q$. Their
variable $q$ is then our $(-q)^{1/2}$. Identify $e_J$ with the ordered
Clifford monomial $\boldsymbol{\psi}_J$ of
\cite[Notation~3.11]{Spin}. In this basis the matrices in
\cite[Proposition~5.2]{Spin} are
$-(-q)^{-1/2}E_j$, $-(-q)^{1/2}F_j$ and $K_j$, respectively.
Indeed, each allowed move on adjacent positions contributes a
minus sign from the Clifford generators, and the diagonal operators
give the displayed powers. The coproduct in
\cite[Definition~4.2]{Spin} is \eqref{cop}, so the same scalars
relate the operators on $S\otimes S$.

For $e_J\otimes e_L$, let $u$ and $v$ count the elements of
$J$ and $L$, respectively, strictly less than $k$. If the two
bits at $k$ differ, the $k$th summand in \cite[Definition~5.6]{Spin}
exchanges them with coefficient
\[
 (-1)^{u+v}(-q)^{u-v}=q^{u-v}.
\]
Here the sign comes from moving the Clifford generators past the
preceding entries. The summand vanishes when the bits agree.
This gives precisely \eqref{C}. Hence \cite[Proposition~5.8]{Spin}
gives the commutation relations after adjoining $(-q)^{1/2}$,
and therefore over $\Q(q)$.
\end{proof}

\begin{lem}\label{spinbar}
On $S^a\otimes S^b$ we have
$\Psi_{1-a,1-b}\mathsf{C}_{ab}=\mathsf{C}_{ab}\Psi_{a,b}$.
\end{lem}
\begin{proof}
For $1\leq d\leq r$ with $d\equiv a+b\pmod2$ put
$J_d=\{r-d+1,\ldots,r\}$ and
\[
 v_{d,a}=\sum_{\substack{J\subseteq J_d\\ |J|\equiv a\ (2)}}
              q^{h(J)} e_J\otimes e_{J_d\setminus J}.
\]
When $a=b$ put $v_{0,a}=e_{A_a}\otimes e_{A_a}$.
By \cite[Propositions~5.5 and~5.10]{Spin}, these vectors span
the highest weight lines of $S^a\otimes S^b$, with
\[
 \mathsf{C}v_{d,a}=[d]_q v_{d,1-a}\quad(d>0),\qquad
 \mathsf{C}v_{0,a}=0.
\]
The subset indexing the lowest weight
$\lambda_{\rm low}$ of $S^a$ contains $1,\ldots,r-1$, with $r$
included according to parity. Hence
$\htg(\lambda_{\rm low}-\mu_J)=h(J)-\binom r2$ by \eqref{spinheight}.
For $d\geq2$ the vectors $v_{d,0},v_{d,1}$ are therefore
$q^{\binom r2}$ times the corresponding vectors in
\cite[Proposition~5.5]{Spin}. The common scalar leaves the
coefficient $[d]_q$ unchanged. For $d=0,1$ the formulas follow
directly from \eqref{C}.

Since $\Psi_{a,b}(xv)=\psi(x)\Psi_{a,b}(v)$ for $x\in U_D$,
$\Psi_{a,b}$ preserves each highest weight line.
Every nonconstant term of the quasi-$R$-matrix lowers the weight
in $S^a$. Projection onto $\Q(q)e_{A_a}\otimes S^b$ therefore
takes $\Psi_{a,b}v$ to the projection of $v$ with $q$ inverted
in its coefficients. Writing $\triangle$ for symmetric
difference, we obtain $e_{A_a}\otimes e_{J_d\triangle A_a}$
as the projection of $v_{d,a}$ for $d>0$ and $v_{0,a}$ for $d=0$. Hence $\Psi_{a,b}v_{d,a}=v_{d,a}$.

As $\overline{[d]_q}=[d]_q$, the two maps in the assertion agree
on each $v_{d,a}$. By \cref{spincommute} both satisfy
$g(xv)=\psi(x)g(v)$ for $x\in U_D$. The highest weight vectors
generate $S^a\otimes S^b$ by semisimplicity.
\end{proof}

For a homogeneous element $X=x1_\zeta$ of degree $d$ and
$\zeta(\underline{p})=\zeta$, set
\begin{equation}\label{restriction}
 \underline{p}'=\underline{p}+\sum_i d_i\delta_i,\qquad
 X_{\underline{p}}=\rho_r(X)|_{T_{\underline{p}}}\colon
 T_{\underline{p}}\longrightarrow T_{\underline{p}'} .
\end{equation}
Each letter $B_i$ changes the row parities by $\delta_i$ in
\eqref{C}, so $\underline{p}'$ depends only on $\underline{p}$ and
$d$, and $\zeta(\underline{p}')=\zeta-\alpha(d)$.

\begin{prop}\label{spinprop}
The action $\rho_r\colon\U\to\End_{U_D}(S^{\otimes m})$ satisfies
$\Psi\rho_r(x)=\rho_r(\psi_\mathrm{i}(x))\Psi$ for $x\in\U$.
For $X=C_b1_{\zeta(\underline{p})}$ and
$\mathbf{I}\in\mathcal I(T_{\underline{p}})$ we have
\[
 X_{\underline{p}}e_{\mathbf{I}}\in
 \bigoplus_{\mathbf{J}\in\mathcal I(T_{\underline{p}'})}\A e_{\mathbf{J}},
 \qquad
 \Psi_{\underline{p}'}X_{\underline{p}}=X_{\underline{p}}\Psi_{\underline{p}}.
\]
\end{prop}

\begin{proof}
On $T_{\underline{p}}$ the operator $\mathsf C_i$ acts by
$\mathsf C_{p_i p_{i+1}}$ on $S^{p_i}\otimes S^{p_{i+1}}$ and by
the identity on each $S^{p_j}$ with $j\ne i,i+1$.
It is $U_D$-linear by \cref{spincommute}. By \cref{spinbar} and
naturality of $\Theta$ in \eqref{tensorbar}, it satisfies
$\Psi_{\underline{p}+\delta_i}\mathsf C_i
=\mathsf C_i\Psi_{\underline{p}}$.
Each $\rho_r(1_\zeta)$ projects onto a direct
sum of the $T_{\underline{p}}$ and hence commutes with
$U_D$ and $\Psi$. Since $\psi_\mathrm{i}$ fixes $B_i,1_\zeta$
and inverts $q$, the asserted bar identity holds on $\U$.
For $X=C_b1_{\zeta(\underline{p})}$ we have $\psi_{\mathrm{i}}(X)=X$.
Restricting to $T_{\underline{p}}$ gives the assertion with
$\underline{p}'=\underline{p}+\sum_i|b|_i\delta_i$ by
\cref{top} and \eqref{restriction}. Integrality follows from
\cref{spincolumns}.
\end{proof}

\section{Trace and bilinear form}\label{moments}

In this section, we recover the bilinear form on
$\U1_{\zeta(\underline{p})}$ as a limit of normalized traces on
$T_{\underline{p}}$ (\cref{moment}). For $X=C_b1_{\zeta(\underline{p})}$
the corresponding invariant linear form is $f_{X_{\underline{p}}}$.
To apply \cref{rigidity}, we need the analogue of \eqref{an} for
these forms. With the initial and final row parities fixed, their
pairings are weighted traces by \cref{tracepair}. The limit formula
therefore gives almost orthonormality for all sufficiently large
$r$ (\cref{almost}).

\subsection{The trace formula}\label{traceformula}
For $x,y\in\mathbf{U}^{\mathrm{i}}$ and $\zeta\in X_\mathrm{i}$,
the form of \cref{form} is given by the highest weight limit
\cite[\S7.2]{BW}, \cite[(5.30)--(5.32)]{BWW}
\[
 (x1_\zeta,y1_\zeta)_\mathrm{i}=
 \lim_{\substack{\bar\lambda=\zeta\\ \lambda\to\infty}}
 (xv_\lambda,yv_\lambda)_\lambda .
\]
Here $(\, ,\,)_\lambda$ is the normalized form on $L(\lambda)$
in the proof of \cref{form}. The limit is taken in $\Q((q^{-1}))$
as $\langle h_i,\lambda\rangle\to\infty$ for every $i\in I$.

For the spin representation we vary the rank $r$ of $U_D$.
After $q\mapsto -q$ the coefficient of evaluation in \eqref{cap}
at $\mu_J$ is $q^{-h(J)}$. The square of the product of these
coefficients over the $m$ rows defines a diagonal operator $Q_r$
on $S^{\otimes m}$ by
\[
 Q_r e_{\mathbf{J}}=q^{-2\mathcal H(\mathbf{J})}e_{\mathbf{J}},\qquad
 \mathcal H(\mathbf{J})=\sum_{a=1}^m h(J_a)
             =\sum_{k=1}^r (r-k)\sum_{a=1}^m b_{ak}.
\]
For an endomorphism $L$ of $S^{\otimes m}$ put
\begin{equation}\label{normalizedtraces}
 \tau_r(L)=\frac{\tr(Q_r L)}{\tr Q_r},\qquad
 \tau_{r,\underline{p}}(L)=\frac{\tr_{T_{\underline{p}}}(Q_r L_{\underline{p},\underline{p}})}{\tr_{T_{\underline{p}}}Q_r}.
\end{equation}
Here $L_{\underline{p},\underline{p}}$ is the diagonal block of $L$
on $T_{\underline{p}}$. Each $\mathsf C_i$ preserves the column
sums by \eqref{C} and hence commutes with $Q_r$. Thus $\tau_r$
is a trace on the algebra generated by the $\mathsf C_i$.
The projection onto $T_{\underline{p}}$ need not commute with
$\mathsf C_i$, so we use cyclicity only for the full trace.
In each row the parity determines the last bit once the first $r-1$
bits are fixed. The last bit contributes zero to the height, whence
\begin{equation}\label{mass}
 \tr_{T_{\underline{p}}}Q_r
   =2^{-m}\tr Q_r=\prod_{k=1}^{r-1}(1+q^{-2k})^m
                              \in1+q^{-2}\Z[q^{-1}].
\end{equation}

For a word $w$ in $\{1,\ldots,m-1\}$ put
$\mathsf C_w=\rho_r(B_w)$.

\begin{theo}\label{moment}
For every word $w$ and every choice of row parities $\underline{p}$,
\[
 \lim_{r\to\infty}\tau_{r,\underline{p}}(\mathsf C_w)
   =\lim_{r\to\infty}\tau_r(\mathsf C_w)=W(B_w)
   \qquad\text{in }\Q((q^{-1})).
\]
\end{theo}

The proof of \cref{moment} is given in Appendix~\ref{apptrace}.
For $\zeta=\zeta(\underline{p})$ and $x,y\in\mathbf{U}^{\mathrm{i}}$,
write $x^*y$ as a finite linear combination of words with
coefficients in $\Q(q)$ independent of $r$. By \cref{moment}
and \eqref{isom},
\begin{equation}\label{spinlimit}
 (x1_\zeta,y1_\zeta)_\mathrm{i}
 =\lim_{r\to\infty}\tau_{r,\underline{p}}\bigl(\rho_r(x^*y)\bigr).
\end{equation}

\subsection{Almost orthonormality}
For $X\in\Hom_{U_D}(T_{\underline{p}},T_{\underline{p}'})$ let
$f_X$ be the invariant linear form of \eqref{fx}. Write
\[
 X e_{\mathbf{I}}=\sum_{\mathbf{J}\in\mathcal I(T_{\underline{p}'})}
    X_{\mathbf{J},\mathbf{I}}e_{\mathbf{J}}
       \qquad(\mathbf{I}\in\mathcal I(T_{\underline{p}})).
\]
For $\mathbf{J}=(J_1,\ldots,J_m)\in\mathcal I(T_{\underline{p}'})$ set
$e_{\mathbf{J}}^\vee=e_{J_m^c}\otimes\cdots\otimes e_{J_1^c}$,
where $J_a^c=\{1,\ldots,r\}\setminus J_a$. Since
$\mu_{J_a^c}=-\mu_{J_a}$, we have
\[
 \mathbf{B}((S^{p_a'})^\vee)
   =\{e_{J_a^c}\mid |J_a|\equiv p_a'\pmod2\}.
\]
Write $e_{\mathbf{J}}^*$ for the coordinate functional dual to
$e_{\mathbf{J}}$. For $T=T_{\underline{p}'}^\vee\otimes T_{\underline{p}}$,
let $\langle\, ,\,\rangle$ be the symmetric bilinear form on $T^*$
dual to $(\, ,\,)_\otimes$, that is,
\begin{equation}\label{dualpairing}
 \langle f,g\rangle=\sum_{a\in\mathcal I(T)}f(e_a)g(e_a)
                       \qquad(f,g\in T^*).
\end{equation}

\begin{lem}\label{tracepair}
For restrictions $X,Y\colon T_{\underline{p}}\to T_{\underline{p}'}$
of the action of $\U$, we have
\begin{align}
 f_X(e_{\mathbf{J}}^\vee\otimes e_{\mathbf{I}})
      &=q^{-\mathcal H(\mathbf{J})}X_{\mathbf{J},\mathbf{I}},\label{dot1}\\
 \langle f_X,f_Y\rangle
      &=\tr_{T_{\underline{p}}}(Q_r X^{\mathsf{T}}Y).\label{dot2}
\end{align}
\end{lem}
\begin{proof}
For $1\leq j\leq m$, substituting $-q$ for $q$ in \eqref{cap}
and using \eqref{spinheight} gives
$c_{S^{p_j'}}(e_{J_j^c}\otimes e_{J_j})=q^{-h(J_j)}$.
Multiplying these coefficients identifies
$e_{\mathbf{J}}^\vee$ under evaluation with
$q^{-\mathcal H(\mathbf{J})}e_{\mathbf{J}}^*$, giving \eqref{dot1}.
Every exchange in \eqref{C} preserves the column sums, so
$\mathcal H(\mathbf{J})=\mathcal H(\mathbf{I})$ whenever
$X_{\mathbf{J},\mathbf{I}}\ne0$. Consequently
\[
 \langle f_X,f_Y\rangle=
 \sum_{\mathbf{I}}q^{-2\mathcal H(\mathbf{I})}
       \sum_{\mathbf{J}}X_{\mathbf{J},\mathbf{I}}Y_{\mathbf{J},\mathbf{I}}
 =\tr_{T_{\underline{p}}}(Q_r X^{\mathsf{T}}Y).\qedhere
\]
\end{proof}

Fix $\underline{p}$ and put $\zeta=\zeta(\underline{p})$.
Let $X=C_b1_\zeta$ and $Y=C_c1_\zeta$ be $\mathrm{i}$canonical
basis elements for which \eqref{restriction} gives the same
$\underline{p}'$.

\begin{cor}\label{almost}
For sufficiently large $r$ we have
\[
 \langle f_{X_{\underline{p}}},f_{Y_{\underline{p}}}\rangle\in\delta_{bc}+q^{-1}\Z[q^{-1}].
\]
\end{cor}
\begin{proof}
Each $\mathsf C_i$ is symmetric and $*$ reverses words. Thus
$\rho_r(C_b^*)=\rho_r(C_b)^{\mathsf T}$. Since $Y$ maps
$T_{\underline{p}}$ to $T_{\underline{p}'}$ and $C_b^*$ maps
$T_{\underline{p}'}$ back to $T_{\underline{p}}$ by \eqref{restriction},
\[
 X_{\underline{p}}^{\mathsf{T}}Y_{\underline{p}}
   =\rho_r(C_b^*C_c)|_{T_{\underline{p}}} .
\]
By \eqref{dot2}, \eqref{spinlimit} and \eqref{isom},
\begin{equation}\label{near}
 \frac{\langle f_{X_{\underline{p}}},f_{Y_{\underline{p}}}\rangle}{\tr_{T_{\underline{p}}} Q_r}
 =\tau_{r,\underline{p}}(\rho_r(C_b^*C_c))
 \ \longrightarrow\ W(C_b^*C_c)\in\delta_{bc}+q^{-1}\Z[[q^{-1}]] .
\end{equation}
The congruence follows from \eqref{an}. As $\tr_{T_{\underline{p}}}Q_r$
is congruent to one modulo $q^{-1}$ by \eqref{mass}, the pairing
itself lies in $\delta_{bc}+q^{-1}\Q[[q^{-1}]]$ for sufficiently
large $r$. The two functionals have coordinates in $\A$ by
\cref{spinprop} and \eqref{dot1}, so their pairing lies in $\A$.
The assertion follows from
$\A\cap q^{-1}\Q[[q^{-1}]]=q^{-1}\Z[q^{-1}]$.
\end{proof}

\section{Positivity of the \texorpdfstring{$\mathrm{i}$}{i}canonical basis}\label{final}

In this section, we identify $m_{X,Y}^Z$ with a coefficient of
composition in the bases of \cref{hombasis}. To recover an individual
coefficient, we must distinguish the image of $Z$ from those of
the other terms of $XY$. Almost orthonormality in large rank
(\cref{almost}) determines the leading coordinates of the invariant
forms up to sign. Adjoining zero columns to the matrices in
\eqref{C} allows us to compare these coordinates in different
ranks. We determine the signs by comparing the canonical basis
expansion of $F_w$ with the expansion of $(B_w1_\zeta)_{\underline{p}}$
in the basis of \cref{hombasis}.

\subsection{Images of the \texorpdfstring{$\mathrm{i}$}{i}canonical basis}
Fix row parities $\underline{p},\underline{p}'$, put
$\zeta=\zeta(\underline{p})$ and set
\[
 \Omega=\left\{C_b1_\zeta\ \middle|\ b\in\mathbf{B}(\infty),\
       \underline{p}'=\underline{p}+\sum_i |b|_i\delta_i\right\}.
\]
For $X\in\Omega$, recall from \eqref{restriction} that
\[
 X_{\underline{p}}=\rho_r(X)|_{T_{\underline{p}}}\colon
 T_{\underline{p}}\longrightarrow T_{\underline{p}'} .
\]

\begin{theo}\label{recognition}
For every $r\geq4$ the nonzero maps $X_{\underline{p}}$, $X\in\Omega$,
are distinct elements of $\mathbf{B}(T_{\underline{p}},T_{\underline{p}'})$.
If $X=C_b1_\zeta\in\Omega$ and $r\geq m+\htg(|b|)$, then
$X_{\underline{p}}\ne0$.
\end{theo}

\begin{proof}
Fix $r\geq4$. For $X\in\Omega$ write $f_X^{(r)}$ for the invariant
linear form associated with $X_{\underline{p}}$ in rank $r$ by
\eqref{fx}. Given a finite subset of $\Omega$, choose $R\geq r$
sufficiently large that \cref{almost} gives
\[
 \langle f_X^{(R)},f_Y^{(R)}\rangle
   \equiv\delta_{X,Y}\pmod{q^{-1}\Z[q^{-1}]}
\]
for all $X,Y$ in this subset. The coordinate functionals dual to
the pure tensor basis in rank $R$ are orthonormal by \eqref{dualpairing}.
The $f_X^{(R)}$ belong to their $\A$-span by \cref{spinprop} and
\eqref{dot1}. Hence \cref{rigidity} gives distinct labels $a_X$
and signs $\epsilon_X$ such that
\[
 f_X^{(R)}(e_d)\equiv\epsilon_X\delta_{a_X,d}
                         \pmod{q^{-1}\Z[q^{-1}]}
\]
for every pure tensor basis vector $e_d$ in rank $R$.

For a matrix $\mathbf{I}$ with $r$ columns write $\mathbf{I}^+$
for the matrix obtained by adjoining $R-r$ zero columns on the
left. This preserves all row parities. By \eqref{C}, no exchange
is possible in the new columns and the coefficients of all other
exchanges are unchanged. By \eqref{spinheight} each row has the
same height as before, so $\mathcal H(\mathbf{J}^+)=\mathcal H(\mathbf{J})$.
Thus \eqref{dot1} gives
\[
 f_X^{(r)}(e_{\mathbf{J}}^{\vee}\otimes e_{\mathbf{I}})
 =f_X^{(R)}(e_{\mathbf{J}^+}^{\vee}\otimes e_{\mathbf{I}^+}).
\]
Here the complements in $e_{\mathbf{J}^+}^{\vee}$ are taken in
$\{1,\ldots,R\}$, so the new entries in the dual rows are all one.
For each $X$ there is at most one pair $(\mathbf{J},\mathbf{I})$
whose image has label $a_X$, and distinct labels give distinct
pairs whenever they exist. Applying this argument to singletons
and pairs in $\Omega$, we see that the $f_X^{(r)}$ take values
in $\Z[q^{-1}]$ on the pure tensor basis and that their nonzero
reductions modulo $q^{-1}$ are distinct coordinate functionals
up to sign.

Put $T=T_{\underline{p}'}^\vee\otimes T_{\underline{p}}$ in rank $r$.
By \cref{spinprop}, $X_{\underline{p}}\Psi_{\underline{p}}
=\Psi_{\underline{p}'}X_{\underline{p}}$. Each evaluation on a
half-spin module is a based quotient by \cref{normalization},
also after $q\mapsto -q$. Applying \eqref{tensorquotient}
successively to \eqref{dualproduct} gives the same assertion for
$c_{T_{\underline{p}'}}$. By \eqref{fx} and naturality of $\Theta$
in \eqref{tensorbar},
\[
 f_X^{(r)}(\Psi_T v)
 =c_{T_{\underline{p}'}}\Psi_{T_{\underline{p}'}^\vee\otimes T_{\underline{p}'}}
           (\id\otimes X_{\underline{p}})v
 =\overline{f_X^{(r)}(v)} .
\]
It follows from \eqref{quotienttest} that
\[
 f_X^{(r)}(v_a)\in\Z,\qquad
 f_X^{(r)}(v_a)\equiv f_X^{(r)}(e_a)\pmod{q^{-1}\Z[q^{-1}]}
                    \qquad(a\in\mathcal I(T)).
\]
Thus the nonzero $f_X^{(r)}$ are, up to sign, distinct coordinate
functionals in the canonical basis. Since they vanish on $T_{\rm nt}$,
\cref{trivialquotient,hombasis} identify the nonzero $X_{\underline{p}}$
with distinct basis elements up to sign.

For each $i$ apply this conclusion to $X=B_i1_\zeta=C_{F_i}1_\zeta$
(\cref{top}) with parity pair
$(\underline{p},\underline{p}+\delta_i)$. By \eqref{C} and \eqref{dot1},
$f_X^{(r)}$ takes values in $\N[q,q^{-1}]$ on the pure tensor basis.
Hence any nonzero reduction has sign $+1$. Thus for every initial
row parity $\underline{p}$ the restriction of $B_i$ is zero or
a basis element.
Under \eqref{fx} the identity of $T_{\underline{p}}$ corresponds
to the iterated evaluation $c_{T_{\underline{p}}}$, a based
quotient. Hence $\id_{T_{\underline{p}}}$ belongs to
$\mathbf{B}(T_{\underline{p}},T_{\underline{p}})$.

Let $X=C_b1_\zeta\in\Omega$ with $X_{\underline{p}}\ne0$.
Choose a word $w$ of content $|b|$ such that $[b](F_w)\ne0$.
Such a word exists since the $F_w$ of content $|b|$ span the
corresponding homogeneous component of $\mathbf{U}^-$. By \cref{top} and
\cite[(4.3)--(4.4) and Theorem~4.5]{VV},
\[
       [C_b1_\zeta](B_w1_\zeta)=[b](F_w)\in\N[q,q^{-1}]\setminus\{0\}.
\]
Indeed, $F_w$ is the class of the induction product of the
one-letter projectives of the quiver Hecke algebra. By
\cite[Theorem~4.5]{VV} the classes of indecomposable projectives
are the $q^d b'$ with $d\in\Z$ and $b'\in\mathbf{B}(\infty)$, so
the coefficient of $q^d$ in $[b](F_w)$ is the number of summands
of class $q^d b$ in this induction product.

By \eqref{parity} and \eqref{restriction}, all basis elements
occurring in $B_w1_\zeta$ belong to $\Omega$. Their nonzero
images are distinct up to sign. Writing $X_{\underline{p}}=\epsilon X_a$
with $\epsilon\in\{1,-1\}$, we obtain
\[
 [X_a]\bigl((B_w1_\zeta)_{\underline{p}}\bigr)
    =\epsilon[C_b1_\zeta](B_w1_\zeta)=\epsilon[b](F_w).
\]
Each letter of $w$ acts on the corresponding row parities by
zero or by a basis element. Hence the coefficient on the left
belongs to $\N[q,q^{-1}]$ by \cref{composition}.
Since $[b](F_w)$ is nonzero and belongs to $\N[q,q^{-1}]$, we
have $\epsilon=1$. This proves the first assertion.

Now let $X=C_b1_\zeta$ and $r\geq m+\htg(|b|)$. For each $i$
choose $n_i\in\{|b|_i,|b|_i+1\}$ congruent to
$p_{i+1}-p_i$ modulo two. Form a matrix with $n_i$ columns
having ones precisely in rows $i+1,\ldots,m$ for each $i$.
Add $p_1$ full columns, with $p_1$
represented by $0$ or $1$, and fill the remaining columns with
zeros. This is possible since
$p_1+\sum_i n_i\leq m+\htg(|b|)$.
Row $a$ contains $p_1+\sum_{i<a}n_i$ ones and has parity $p_a$.
In the column realization of \cref{spincolumns}, a column with ones
in rows $i+1,\ldots,m$ corresponds to the subset
$\{1,\ldots,m-i\}$, hence to a highest weight vector of weight
$\omega_{m-i}$. After pullback by the diagram automorphism the
resulting tensor $v$ is a highest weight vector of weight
$\lambda=\sum_i n_i\omega_i$.

The $\mathbf{U}$-submodule generated by $v$ is isomorphic to $L(\lambda)$.
By \eqref{highestkernel}, its defining left ideal in $\mathbf{U}^-$
has zero component of degree $|b|$, since $n_i\geq |b|_i$ for all
$i$. Hence $bv\ne0$. By \eqref{parity}, only $\widehat b$ can
contribute to the component of $C_bv$ of weight $\lambda-|b|$.
Choosing $F_i$ from each $B_i$ in $\widehat b$ gives $bv$,
whereas each choice of $D_i$ raises the weight by $2\alpha_i$.
Consequently $X_{\underline{p}}v=C_bv\ne0$.
\end{proof}

\subsection{Positivity of multiplication}

\begin{theo}\label{main}
For $X,Y,Z\in\dot{\mathbf{B}}^\mathrm{i}$ we have
$m_{X,Y}^Z\in\N[q,q^{-1}]$.
\end{theo}
\begin{proof}
If $X,Y$ are not composable, then $XY=0$. Otherwise choose
$\underline{p}$ such that $1_{\zeta(\underline{p})}$ is the right
idempotent of $Y$. Let $d_X,d_Y$ be the degrees of $X,Y$ in
$Q/2Q$. By \eqref{restriction}, the row parities after applying
$Y$ and then $X$ are respectively
\[
 \underline{p}'=\underline{p}+\sum_i(d_Y)_i\delta_i,\qquad
 \underline{p}''=\underline{p}'+\sum_i(d_X)_i\delta_i .
\]
In particular $\zeta(\underline{p}')=\zeta(\underline{p})-\alpha(d_Y)$,
so $1_{\zeta(\underline{p}')}$ is the right idempotent of $X$.
By the multiplication rule and \cref{top}, each term of $XY$
has the left idempotent of $X$, the right idempotent of $Y$ and
degree $d_X+d_Y$. We may assume that $Z$ has these idempotents
and degree, since otherwise $m_{X,Y}^Z=0$.

For $W\in\{X,Y,Z\}$ write $W=C_{b_W}1_{\zeta_W}$. Choose
\begin{equation}\label{rankbound}
 r\geq\max\left\{4,\,m+\max_{W\in\{X,Y,Z\}}\htg(|b_W|)\right\}.
\end{equation}
By \cref{recognition}, $Y_{\underline{p}}$, $X_{\underline{p}'}$
and $Z_{\underline{p}}$ are basis elements for the parity pairs
$(\underline{p},\underline{p}')$, $(\underline{p}',\underline{p}'')$
and $(\underline{p},\underline{p}'')$, respectively. For the last
pair, \cref{recognition} also shows that each term of $XY$ other
than $Z$ acts by zero or by a basis element distinct from
$Z_{\underline{p}}$.
Restricting the expansion of $XY$ to $T_{\underline{p}}$ and
taking the coefficient of $Z_{\underline{p}}$ gives
\begin{equation}\label{restrictioncoeff}
 m_{X,Y}^Z=[Z_{\underline{p}}]
             \bigl(X_{\underline{p}'}Y_{\underline{p}}\bigr)
\end{equation}
 The assertion then follows from
\cref{composition}.
\end{proof}

\subsection{Structure constants}
Fix composable $X,Y\in\dot{\mathbf{B}}^\mathrm{i}$ and
$Z\in\dot{\mathbf{B}}^\mathrm{i}$ with the outer idempotents and
degree of $XY$. Choose $\underline{p},\underline{p}',\underline{p}''$
as in the proof of \cref{main} and take any $r$ satisfying
\eqref{rankbound}.

Write $V_i=S^{p_i'}$ and, for $0\leq i\leq m$, put
\[
 T^{(i)}=T_{\underline{p}''}^\vee\otimes
 V_1\otimes\cdots\otimes V_i\otimes V_i^\vee\otimes\cdots\otimes
 V_1^\vee\otimes T_{\underline{p}},
\]
with the middle product empty for $i=0$. Let $K^{(i)}$ be the
functor of \cref{simple} inducing the map $Z_+$ of
\eqref{insertmaps} from $T^{(i-1)}$ to $T^{(i)}$ and $H_i$
the height $H$ in \eqref{minheight} for
$V_i$. Write $P^{(i)}_b,L^{(i)}_b$ for the projectives and simples
of the category corresponding to $T^{(i)}$ before the change of
parameter. The $i$th $\Ext$ group in \eqref{multformula} is taken
in this category.

By \cref{hombasis,recognition}, the forms associated with
$X_{\underline{p}'}$, $Y_{\underline{p}}$ and $Z_{\underline{p}}$
are based quotients. Hence by \eqref{tensorquotient} there are
unique $b_0\in\mathcal I(T^{(0)})$ and $b_m\in\mathcal I(T^{(m)})$
such that
\[
 f_{Z_{\underline{p}}}(v_{b_0})=1,\qquad
 (f_{X_{\underline{p}'}}\otimes f_{Y_{\underline{p}}})(v_{b_m})=1 .
\]
For $0<i<m$ the labels $b_i$ range over $\mathcal I(T^{(i)})$.

\begin{cor}\label{multiplicity}
The structure constant $m_{X,Y}^Z$ is given by
\begin{equation}\label{multformula}
 m_{X,Y}^Z=
 \sum_{b_1,\ldots,b_{m-1}}\ \sum_{0\leq j_i\leq2H_i}
 q^{\sum_i(H_i-j_i)}
 \prod_{i=1}^m
 \dim_\C\Ext^{j_i}\!
 \left(K^{(i)} P^{(i-1)}_{b_{i-1}},L^{(i)}_{b_i}\sh{j_i}\right).
\end{equation}
\end{cor}
\begin{proof}
By \eqref{restrictioncoeff} and \eqref{compose}, $m_{X,Y}^Z$ is
the $(b_m,b_0)$ entry of the iterated coevaluation. Let
$Z_+^{(i)}(q)$ be the matrix of $Z_+$ in \eqref{insertmaps} for the
pair $V_i,V_i^\vee$. By \cref{normalization} the $i$th coevaluation
has matrix $q^{H_i}Z_+^{(i)}(-q)$ after applying $\chi$. Matrix
multiplication and \eqref{extpositive} give \eqref{multformula}.
\end{proof}

\section{Positivity of actions}\label{modules}

In this section, we deduce from \cref{main} the positivity of the
action of $\dot{\mathbf{B}}^\mathrm{i}$ on tensor products of simple
highest weight modules. For a simple module, Watanabe's stability
theorem identifies each matrix entry with a structure constant
(\cref{modsimple}). In a tensor product the tensor of highest
weight vectors generates only the highest weight summand.
We first treat tensor products of exterior powers by realizing
them as quotients of submodules of simple modules restricted
from a higher rank (\cref{modprojectionlemma}). Every tensor
product in the theorem embeds into one of these compatibly
with the bases.

Write $\mathbf{U}_m=U_q(\mathfrak{sl}_m)$ and use the subscript $m$
also for its weight lattice $P_m$, its simple modules $L_m(\lambda)$
and the bases $\mathbf{B}_m(\infty)$ and $\dot{\mathbf{B}}_m^\mathrm{i}$.
For $T=T_\Lambda$ as in \eqref{tensorsequence}, denote its
$\mathrm{i}$canonical basis by $\mathbf{B}^\mathrm{i}(T)$.
By \cite[Theorems~6.12 and~6.13(1)]{BW} the vector indexed by
$a\in\mathcal I(T)$ is fixed by $\Psi^\mathrm{i}_T$ and belongs to
\begin{equation}\label{modcong}
 v_a+\sum_{\wt v_d>\wt v_a}q^{-1}\Z[q^{-1}]v_d
       \ \subseteq\ e_a+q^{-1}\mathcal L_T .
\end{equation}
Here $\mu>\nu$ means $\mu-\nu\in Q^+\setminus\{0\}$. By
\eqref{tensorcong} and triangularity, $\mathbf{B}^\mathrm{i}(T)$
is a $\Z[q^{-1}]$-basis of $\mathcal L_T$. In particular, a
$\Psi^\mathrm{i}_T$-fixed vector in $q^{-1}\mathcal L_T$ vanishes,
since each of its coordinates in this basis belongs to
$q^{-1}\Z[q^{-1}]\cap q\Z[q]$.

\begin{theo}\label{modaction}
For $X\in\dot{\mathbf{B}}_m^\mathrm{i}$ and
$u,v\in\mathbf{B}^\mathrm{i}(T_\Lambda)$ we have
\[
                        [v](Xu)\in\N[q,q^{-1}].
\]
\end{theo}

\subsection{Simple highest weight modules}
Fix $\lambda\in P_m^+$. For $b\in\mathbf{B}_m(\infty)$ put
$u_b=(bv_\lambda)^\mathrm{i}$ if $bv_\lambda\ne0$ and $u_b=0$
otherwise.

\begin{prop}\label{modsimple}
For $X\in\dot{\mathbf{B}}_m^\mathrm{i}$ and $u_b,u_c\ne0$ we have
\begin{equation}\label{modentry}
       [u_c](Xu_b)=m_{X,C_b1_{\bar\lambda}}^{C_c1_{\bar\lambda}} .
\end{equation}
\end{prop}
\begin{proof}
Consider the homomorphism of $\mathbf{U}_m^\mathrm{i}$-modules
\[
 \pi_\lambda\colon\dot{\mathbf{U}}_m^\mathrm{i}1_{\bar\lambda}
 \longrightarrow L_m(\lambda),\qquad x1_{\bar\lambda}\longmapsto xv_\lambda .
\]
By Watanabe \cite[\S3.3, Theorem~6.2.8 and Remark~6.2.9]{Wata},
\begin{equation}\label{modprojection}
          \pi_\lambda(C_d1_{\bar\lambda})=u_d
                  \qquad(d\in\mathbf{B}_m(\infty)).
\end{equation}
Indeed, in the notation of \cite{Wata} we have $\tau=\id$,
$s_i=0$ and $\sigma=0$, giving $\varsigma_i=q^{-1}$ and
$\kappa_i=0$. The stability theorem extends
\eqref{stablelift} to every dominant $\lambda$, with the convention
$u_d=0$ if $dv_\lambda=0$.
Applying $\pi_\lambda$ to $XC_b1_{\bar\lambda}$ gives
\[
 Xu_b=\sum_{d:\,dv_\lambda\ne0}
             m_{X,C_b1_{\bar\lambda}}^{C_d1_{\bar\lambda}}u_d .
\]
The nonzero $u_d$ are distinct by \eqref{simplecb} and \cref{modulebasis}.
\end{proof}

Let $N=m+n$ and $J=\{n+1,\ldots,N-1\}$. To apply
\cref{modsimple} in higher rank, we compare the
$\mathrm{i}$canonical bases of $\dot{\mathbf{U}}_m^\mathrm{i}$
and $\dot{\mathbf{U}}_N^\mathrm{i}$ under restriction.
Let $\iota\colon\mathbf{U}_m\hookrightarrow\mathbf{U}_N$ be the
inclusion given by $i\mapsto n+i$. Write $\gamma|_J\in P_m/2P_m$
for the restriction of $\gamma\in P_N/2P_N$ to the simple coroots in $J$.

We claim that $\iota(\mathbf{B}_m(\infty))\subseteq\mathbf{B}_N(\infty)$.
Since $a_{n+i,n+j}=a_{ij}$, induction on the length of a word in
the $F_j$ using \eqref{skew} gives
$\,{}_{n+i}R\,\iota(x)=\iota({}_iR\,x)$ for every $x\in\mathbf{U}_m^-$.
Thus if $x=\sum_k F_i^{(k)}x_k$ with
$\,{}_iR(x_k)=0$, then
\[
 \iota(x)=\sum_k F_{n+i}^{(k)}\iota(x_k),\qquad
 {}_{n+i}R\,\iota(x_k)=0 .
\]
Uniqueness of the string decomposition gives
$\iota\widetilde f_i=\widetilde f_{n+i}\iota$. Hence $\iota$
carries the crystal lattice of $\mathbf{U}_m^-$ into that of
$\mathbf{U}_N^-$. It also commutes
with the bar and preserves the divided power form.

Let $b\in\mathbf{B}_m(\infty)$. By \eqref{crystallift} its residue
is represented by $\widetilde f_{i_1}\cdots\widetilde f_{i_l}1$.
The residue of $\iota(b)$ is therefore represented by
$\widetilde f_{n+i_1}\cdots\widetilde f_{n+i_l}1$. It is nonzero,
since $\iota(b)\ne0$ belongs to the intersection on the left of
\eqref{crystallift} for $\mathbf{U}_N^-$ and the projection is
injective there. Thus $\iota(b)$ is the canonical basis element
lifting this residue. We identify $b$ with $\iota(b)$ and write
$C_b^N1_\gamma$ for the corresponding element of
$\dot{\mathbf{B}}_N^\mathrm{i}$.

On restriction of any finite-dimensional type $1$ $\mathbf{U}_N$-module
to $\mathbf{U}_m$, the action of $C_b1_\zeta$ is given by
\begin{equation}\label{modlift}
                   \sum_{\gamma|_J=\zeta} C_b^N1_\gamma .
\end{equation}
To prove \eqref{modlift}, fix $\gamma$ with $\gamma|_J=\zeta$.
Since $\iota(B_i)=B_{n+i}$, \eqref{modifiedspace} gives a linear map
\[
 \iota_\gamma\colon\dot{\mathbf{U}}_m^\mathrm{i}1_\zeta
 \longrightarrow\dot{\mathbf{U}}_N^\mathrm{i}1_\gamma,\qquad
 x1_\zeta\longmapsto\iota(x)1_\gamma .
\]
This map commutes with the bar since both bars fix the generators
$B_i$ and the idempotents. As $\alpha_{n+i}|_J=\alpha_i$, each
intermediate weight in a product of $\mathrm{i}$divided powers
restricts to the corresponding weight for $\mathbf{U}_m$. Hence
the parities in \eqref{splitpower} agree at every step. Since the
$\mathrm{i}$divided powers generate the integral form,
$\iota_\gamma$ preserves integrality.

The matching formula \eqref{wick} involves only the Cartan entries
of the letters occurring in the word. Thus $\iota_\gamma$ is an
isometry by \eqref{isom}. By \eqref{an} and \cref{rigidity},
$\iota_\gamma(C_b1_\zeta)$ is an $\mathrm{i}$canonical basis
element up to sign. Its leading term is $b$ with coefficient one
by \eqref{parity}, since replacing $F_i$ by $F_{n+i}$ identifies
the two leading terms. Hence
\[
                 \iota_\gamma(C_b1_\zeta)=C_b^N1_\gamma .
\]
Summing over $\gamma$ gives \eqref{modlift}, since $1_\zeta$
acts as the sum of the projections $1_\gamma$ with
$\gamma|_J=\zeta$.

\subsection{A projection onto exterior powers}\label{modexterior}
Write $V_s$ for the natural $\mathbf{U}_s$-module. For $1\leq k<s$
the fundamental module $\bigwedge\nolimits_q^k V_s=L_s(\omega_k)$ has
canonical basis $\{e_C\}$ indexed by the $k$-element subsets of
$I_s=\{1,\ldots,s\}$. Put $I_0=\varnothing$. The highest vector
is $e_{I_k}$, and $F_i$ replaces $i$ by $i+1$ if $i\in C$ and
$i+1\notin C$, and acts by zero otherwise. The rule for $E_i$
is the reverse one. Indeed, $\omega_k$ is minuscule and each nontrivial simple
root string has length one.

Fix $1\leq k_j<m$ for $1\leq j\leq d$. Put
\[
 h_j=\sum_{t=j}^d k_t,\qquad h_{d+1}=0,\qquad p_j=h_{j+1},
 \qquad n=h_1,\qquad N=m+n .
\]
We shall obtain
\[
 T=\bigotimes_{j=1}^d\bigwedge\nolimits_q^{k_j}V_m
 \quad\text{from}\quad
 M=L_N\Big(\sum_{j=1}^d\omega_{h_j}\Big)
 \ \subseteq\ \widetilde T=\bigotimes_{j=1}^d\bigwedge\nolimits_q^{h_j}V_N .
\]
The inclusion sends the highest vector to
$e_{I_{h_1}}\otimes\cdots\otimes e_{I_{h_d}}$ and preserves the
canonical basis by \cite[Proposition~2.11]{BWT}. Tensor products
of such inclusions preserve the canonical basis by naturality
of $\Theta$ in \eqref{tensorbar} and the congruence
\eqref{tensorcong}. Each such inclusion commutes with $\Upsilon$,
so it also preserves the $\mathrm{i}$canonical basis by
\eqref{modcong}.

Define $P\colon\widetilde T\to T$ on the pure tensors by
\begin{equation}\label{modpattern}
 P(e_{C_1}\otimes\cdots\otimes e_{C_d})
       =e_{D_1}\otimes\cdots\otimes e_{D_d}
 \quad\text{if}\quad
 C_j=I_{p_j}\sqcup(n+D_j)\quad(1\leq j\leq d),
\end{equation}
where $D_j\subseteq I_m$, $|D_j|=k_j$ and
$n+D_j=\{n+b\mid b\in D_j\}$. Set $P$ equal to zero on the
remaining tensors. The generators on $J$ act only on the last $m$
indices, so $P$ is a $\mathbf{U}_m$-module homomorphism.

For a weight $\mu$ of $\widetilde T$ let $c_a$ be the coefficient of
$\alpha_a$ in $\sum_j\omega_{h_j}-\mu$ for $1\leq a\leq n$.
On a tensor of weight $\mu$ one has
\[
 c_a=\sum_j\big(\min(a,h_j)-|C_j\cap I_a|\big).
\]
Indeed, among the $F_i$ only $F_a$ changes the number of entries
in $I_a$, decreasing it by one. The tuple $c=(c_1,\ldots,c_n)$
is constant on the tensors retained by $P$. Denote this value by
$c^0$ and set
\[
 M_{\leq c^0}=\bigoplus_{\mu:\,c_a\leq c_a^0\ (1\leq a\leq n)}M_\mu .
\]
This is a $\mathbf{U}_m$-submodule since the generators on $J$
preserve $c$. By \eqref{modcong} the $\mathrm{i}$canonical vectors
of $M$ whose ordinary labels have $c\leq c^0$ form a basis of
$M_{\leq c^0}$. In fact, all correction terms have weakly smaller
$c$, and the change of basis on this subspace is unitriangular.

\begin{lem}\label{modprojectionlemma}
The restriction $P\colon M_{\leq c^0}\to T$ is surjective and
maps $\mathbf{B}^\mathrm{i}(M)\cap M_{\leq c^0}$ into
$\mathbf{B}^\mathrm{i}(T)\cup\{0\}$.
\end{lem}
\begin{proof}
Given $D_1,\ldots,D_d$ as in \eqref{modpattern}, choose a bijection
$a\mapsto t(a)$ from $\{p_j+1,\ldots,h_j\}$ to $D_j$ for each
$j$. These intervals partition $I_n$. For $a\in I_n$ let $x_a$
be the right-nested ordinary commutator of
$F_{n+t(a)-1},\ldots,F_a$, with a single letter interpreted as
itself. At $q=1$ it specializes to the matrix unit
$\mathrm E_{n+t(a),a}$. Apply $x_1\cdots x_n$ to the highest
vector of $M$. The result belongs to $M_{\leq c^0}$, since its
weight differs from the highest weight by replacing each $a\in I_n$
once by $n+t(a)$, as in \eqref{modpattern}.

At $q=1$ each matrix unit acts by the sum of its actions on the
individual factors. For $p_j<a\leq h_j$, the entry $a$ occurs
initially in precisely the first $j$ factors. The only choice
surviving $P$ removes $a$ from the $j$th factor, since the first
$j-1$ factors must retain it and no operation reinserts it. The
entries inserted in each factor are distinct. Thus the projection
at $q=1$ is $\pm e_{D_1}\otimes\cdots\otimes e_{D_d}$. As the
$D_j$ vary, the matrix of these projected vectors is regular at
$q=1$ by \eqref{cop} and has determinant $\pm1$ there. This proves
surjectivity over $\Q(q)$.

We show that $P\Psi_{\widetilde T}=\Psi_T P$ on the sum
of weight spaces with $c=c^0$. At this value of $c$, the total
number $\nu_b$ of occurrences of each $b\leq n$ is fixed, since
$c$ determines the number of entries in each $I_a$. For
$1\leq s\leq d$ and $1\leq a\leq n$ we have
\begin{equation}\label{modbound}
 \sum_{j=1}^s |C_j\cap I_a|\leq\sum_{b=1}^a\min(s,\nu_b).
\end{equation}
For fixed $s$ the number of occurrences of $b$ among the first
$s$ factors is at most $\min(s,\nu_b)$. Thus equality for all
$s,a$ means that each $b\leq n$ occurs in precisely the first
$\nu_b$ factors. Since $\nu_b=\#\{j\mid p_j\geq b\}$ and
$p_1>\cdots>p_d=0$, this is exactly the condition in
\eqref{modpattern}.

Apply \eqref{tensorbar} recursively, separating the last factor
at each step. A homogeneous term of $\Theta$ of degree
$\beta=\sum_i r_i\alpha_i$ on the first $t$ factors lowers the
weight of the first $t-1$ factors by $\beta$ and raises that of
factor $t$ by $\beta$. Thus the left side of \eqref{modbound}
decreases by $r_a$ for $s=t-1$, is unchanged for $s\geq t$, and
cannot increase for $s<t-1$, since the coproduct of the negative
half distributes negative degrees among the factors. Hence no
tensor killed by $P$ contributes after applying the bar. On a
tensor retained by $P$, every term involving a simple root
outside $J$ makes at least one inequality strict.

The terms of $\Theta$ supported on $J$ form the quasi-$R$-matrix
of $\mathbf{U}_m$. Indeed, taking degrees zero outside $J$ in
\eqref{quasiR} for generators on $J$ gives the same equation
with constant term $1$, which
determines the quasi-$R$-matrix uniquely. These terms act on
\eqref{modpattern} by the corresponding operators on $T$. This
proves the asserted identity for the ordinary bars.

Each homogeneous component of $\Upsilon$ weakly decreases $c$.
Its components supported on $J$ form the quasi-$K$-matrix of
$\mathbf{U}_m$, by taking degrees zero outside $J$ in
\eqref{quasiK} for $B_i$, $i\in J$, and using uniqueness.
Since the ordinary bar preserves weights and $P$ vanishes for
$c\ne c^0$, it follows that
\[
     P\Psi^\mathrm{i}_{\widetilde T}
            =\Psi^\mathrm{i}_T P\qquad\text{on }M_{\leq c^0}.
\]
For $u\in\mathbf{B}^\mathrm{i}(M)\cap M_{\leq c^0}$ we therefore
have $\Psi^\mathrm{i}_T(Pu)=Pu$. By \eqref{modcong} and
\eqref{modpattern}, $Pu$ is congruent modulo $q^{-1}\mathcal L_T$
to a single pure tensor or to zero. The uniqueness following
\eqref{modcong} gives the assertion.
\end{proof}

\begin{proof}[Proof of \cref{modaction}]
First let $T$ be a tensor product of exterior powers as in
\eqref{modpattern}. By \cref{modprojectionlemma} the images of
the indicated basis vectors span $T$, so each
$u\in\mathbf{B}^\mathrm{i}(T)$ has a lift
$\widetilde u\in\mathbf{B}^\mathrm{i}(M)\cap M_{\leq c^0}$.
By \eqref{modlift}, \cref{modsimple} and \cref{main} in type
$A_{N-1}$, the coefficients of $X\widetilde u$ in
$\mathbf{B}^\mathrm{i}(M)$ belong to $\N[q,q^{-1}]$.
Since $X\widetilde u\in M_{\leq c^0}$, applying $P$ gives the
same conclusion for $Xu$ in $\mathbf{B}^\mathrm{i}(T)$.

For general $\Lambda$, embed each $L_m(\lambda_j)$ by its highest
vector into a tensor product of fundamental modules, which in type
$A$ are exterior powers. As for the inclusion $M\subseteq\widetilde T$
in \S\ref{modexterior}, the tensor product of these inclusions
preserves the canonical and the $\mathrm{i}$canonical bases. The
required coefficients are therefore entries of the matrix of $X$
on a tensor product of exterior powers, which lie in
$\N[q,q^{-1}]$ by the first case.
\end{proof}

\begin{rem}
Every nonzero matrix entry in \cref{modaction} is a single
multiplication coefficient, possibly in higher rank.
By the embeddings in the proof of \cref{modaction} it suffices
to consider $T$ in \eqref{modpattern}. For the trivial module
use \eqref{modentry} with $\lambda=0$.

Write $M=L_N(\mu)$. Distinct $\mathrm{i}$canonical basis vectors
of $M$ have distinct leading pure tensors in $\widetilde T$
by the highest weight inclusion and \eqref{modcong}.
By \eqref{modpattern}, $P$ maps the pure tensor basis vectors
it retains bijectively onto the pure tensor basis of $T$.
Thus \cref{modprojectionlemma} gives unique basis lifts
$\widetilde u,\widetilde v$ of $u,v\in\mathbf B^\mathrm{i}(T)$.
Write $\widetilde u=(av_\mu)^\mathrm{i}$ and
$\widetilde v=(cv_\mu)^\mathrm{i}$ for
$a,c\in\mathbf B_N(\infty)$.

Put $\gamma=\overline{\mu-|a|}\in P_N/2P_N$. Every weight of
$\widetilde u$ lies in $\gamma$, since the nonzero homogeneous
terms of $\Upsilon$ have degrees in $2Q^+$, as proved in
\cref{top}. For $X=C_b1_\zeta$, a nonzero entry requires
$\gamma|_J=\zeta$. Only the summand indexed by $\gamma$ in
\eqref{modlift} then contributes. By uniqueness of the lifts
and \eqref{modentry},
\[
 [v](Xu)=[\widetilde v](C_b^N1_\gamma\widetilde u)
   =m_{C_b^N1_\gamma,C_a^N1_{\bar\mu}}^{C_c^N1_{\bar\mu}} .
\]
\end{rem}

\appendix
\section[Proof of the trace formula]{Proof of Theorem~\ref{moment}}\label{apptrace}

In this section, we prove \cref{moment} by computing the limiting
trace of each word in the $B_i$. For fixed $m$ and $w$ the full
trace $\tau_r(\mathsf C_w)$
is a rational function of $q^{-2r}$ regular at zero
(\cref{rational}). It agrees with the normalized trace on each
$T_{\underline{p}}$ whenever $2r>\ell(w)$ (\cref{cutoff}).
It thus suffices to identify the limit of the full trace with
$W(B_w)$ in \eqref{wick}.

For the commuting generators $B_1,B_3,\ldots$, the weighted
spectral distribution on two rows suffices, since the pairs of
rows are disjoint (\cref{law,onecolor}). For arbitrary words we
put $q=e^{h^2}$ and rescale the generators and their iterated
quantum brackets by $h$. If the two traces differed, the first
nonzero coefficient of their difference would induce a nonzero
adjoint-invariant linear functional on
$\operatorname{Sym}(\mathfrak{so}_m(\C))$ (\cref{regular,special}).
Such a functional is determined by its restriction to the
symmetric algebra of the Cartan subalgebra spanned by the
infinitesimal rotations in the coordinate planes
$(1,2),(3,4),\ldots$. This restriction vanishes by the calculation
for $B_1,B_3,\ldots$.

We use the normalized traces in \eqref{normalizedtraces}. For $1\leq a\leq m$
we set $n_a e_{\mathbf{J}}=|J_a|e_{\mathbf{J}}$ and
$\Pi_a=(-1)^{n_a}$.

\subsection{Rational dependence on rank}
\begin{lem}\label{rational}
For each word $w$ there exists $f_w(q,R)\in\Q(q,R)$, regular
at $R=0$, such that $\tau_r(\mathsf C_w)=f_w(q,q^{-2r})$.
As $r\to\infty$, $f_w(q,q^{-2r})\to f_w(q,0)$ in $\Q((q^{-1}))$.
Moreover, $f_w$ is regular at $(q,0)$ for every real $q>1$.
\end{lem}

\begin{proof}
In the column realization of \cref{spincolumns}, put
$\widetilde n_a=n_{m+1-a}$. We use $K_i,F_i,D_i$ for the column
operators before pullback by $i\mapsto m-i$. Thus
$K_i=q^{\widetilde n_i-\widetilde n_{i+1}}$ and
$\mathsf{C}_{m-i}=F_i+D_i$. To keep track of the row sums, introduce
independent variables $z_1,\ldots,z_m$ and put
\[
 Z=\prod_{a=1}^m z_a^{\widetilde n_a},\qquad
 \tr_z(L)=\tr(Q_r ZL),\qquad
 \Theta_r(z)=\tr_z(1)=\prod_{a=1}^m\prod_{k=0}^{r-1}(1+z_aq^{-2k}).
\]
In the expansion of $\mathsf{C}_w$ in the $F_i,D_i$, every word
of nonzero weight changes the row sums and hence has zero trace
against $Q_r Z$. A word of weight zero contains equally many $F_i$
and $D_i$ for each $i$, by linear independence of the simple roots.

Solving \eqref{DF} for $F_jD_i$ moves the $D_i$ to the left
of the $F_j$. Each interchange reduces the number of pairs in
which an $F$ precedes a $D$, or removes two letters. In the
shorter terms commute any $K_i^{-2}$
to the left, at the cost of a power of $q$. Absorbing $K_i^{-2}$
into $Z$ replaces $z$ by the tuple $z'$ in which $z_i,z_{i+1}$
are replaced by $q^{-2}z_i,q^2z_{i+1}$. The change in normalization contributes the factor
\begin{equation}\label{theta}
 \frac{\Theta_r(z')}{\Theta_r(z)}=
 \frac{(1+Rz_i)(1+q^2z_{i+1})}{(1+z_i)(1+q^2Rz_{i+1})},
 \qquad R=q^{-2r}.
\end{equation}

Consider an ordered word $D_{i_1}\cdots D_{i_l}F_{j_1}\cdots F_{j_l}$
with $l>0$, and let $\nu=\sum_i\nu_i\alpha_i$ be the common content
of its two halves. Move the last $D_i$ past the $F_j$ by \eqref{DF}
and then to the front by cyclicity of the ordinary trace. The
term of unchanged length acquires the factor
$q^{(\alpha_i,\nu)}z_{i+1}/z_i$. Indeed, $F_i$ and $D_i$ preserve the
column sums and $D_i Z=(z_{i+1}/z_i) ZD_i$. After $l$ such
cyclic permutations the original word recurs. Its normalized trace
is therefore the sum of the contributions of the shorter terms
divided by
\[
               1-q^{(\nu,\nu)}\prod_i(z_{i+1}/z_i)^{\nu_i}.
\]
This divisor is nonzero for generic $z$ since $\nu\ne0$.
Induction on the word length, starting with $\tr_z(1)/\Theta_r(z)=1$,
expresses $\tr_z(\mathsf{C}_w)/\Theta_r(z)$ as a rational function
$f_w(q,R,z)$ of $q,z$ and $R=q^{-2r}$, with no other dependence on $r$.

The cyclic divisors at shifted tuples of variables may vanish at
$z=\mathbf1=(1,\ldots,1)$. To specialize there, write
\[
            f_w(q,R,z)=\frac{A(R,z)}{G(z)D(R,z)}
\]
with polynomials over $\Q(q)$. The cyclic divisors and the monomials
needed to clear negative powers of $z_a$ contribute only to $G(z)$.
By \eqref{theta}, $D(R,z)$ is a product of factors $1+q^bRz_a$
with $b\in\Z$, so $D(0,\mathbf1)=1$.

At $R=q^{-2r}$ the polynomial $A(R,z)/G(z)$ in $R$ has value
\[
 D(q^{-2r},z)\frac{\tr_z(\mathsf{C}_w)}{\Theta_r(z)},
\]
which is regular at $z=\mathbf1$. Lagrange interpolation in $R$ at more
than $\deg_R A$ distinct such points shows that each coefficient
is regular there. Evaluating the coefficients at $\mathbf1$ and
dividing by $D(R,\mathbf1)$ gives $f_w(q,R)$. For real $q>1$ the
interpolation points remain distinct, and the values used for
interpolation have no poles since $\Theta_r(\mathbf1)>0$,
so the interpolated coefficients have no poles for real $q>1$.
Since $D(0,\mathbf1)=1$, $f_w$ is regular at each such $(q,0)$.

Write $f_w(q,R)-f_w(q,0)=RA_1(R)/D(R,\mathbf1)$ with
$A_1\in\Q(q)[R]$. At $R=q^{-2r}$ the denominator has order zero
in $q^{-1}$ for large $r$. If $A_1\ne0$, the numerator has order
at least $2r$ plus the least order of a nonzero coefficient of
$A_1$. This proves convergence in $\Q((q^{-1}))$.
\end{proof}

For each $r$ the functional $\tau_r\circ\rho_r$ is a trace on
$\mathbf{U}^{\mathrm{i}}$. By \cref{rational}, its limit on words
extends by $\Q(q)$-linearity to a trace $\tau$ with
$\tau(B_w)=f_w(q,0)$.

\subsection{The spectrum on two rows}

Fix a real $q>1$. Since $q^{-2r}\to0$, \cref{rational} gives
$\tau_r(\mathsf C_w)\to f_w(q,0)=\tau(B_w)$ in $\mathbb R$.
We use this specialization to estimate the poles at $q=1$
in \cref{regular}.

Specialize the matrices of $\mathsf C_i$, $Q_r$ and the row parity
operators on the complex vector space with orthonormal basis
$\{e_{\mathbf{J}}\}$. For each eigenvalue
$\lambda$ of the real symmetric matrix $\mathsf C_i$, let $P_\lambda$
be the orthogonal projection
onto its eigenspace. The weights
$\tau_r(P_\lambda)=\tr(Q_rP_\lambda)/\tr Q_r$ are nonnegative
and sum to one, since $Q_r$ is positive definite.

For the spectrum of $\mathsf C_i$ and the parities of its
eigenspaces, see \cite{Wen12,Spin}.

\begin{lem}\label{law}
The eigenvalues of $\mathsf{C}_i$ are $[k]_q$ for $-r\leq k\leq r$.
Let $N_i$ act by the integer $k$ on the $[k]_q$-eigenspace.
Then $\Pi_i\Pi_{i+1}=(-1)^{N_i}$ and, for $z\ne0$,
\begin{equation}\label{gen}
 \tau_r(z^{N_i})=
    \prod_{j=0}^{r-1}
    \frac{(1+z q^{-2j})(1+z^{-1}q^{-2j})}{(1+q^{-2j})^2}.
\end{equation}
\end{lem}
\begin{proof}
The trace factors from rows other than $i,i+1$ cancel. Start
with the empty pair of rows, on which the exchange operator is
zero and the parity is even. Adjoin columns successively on the
left. If there are already $j$ columns, the new column has
height $j$ and the old heights are unchanged.

Write $\mathsf C_{\rm old}$ for the exchange operator on the
old columns. By \eqref{C}, the patterns $00,11$ in the new column
give two copies of $\mathsf C_{\rm old}$. On the summands for
$10,01$ the new operator is
\[
        \begin{pmatrix}q\mathsf C_{\rm old}&1\\1&q^{-1}\mathsf C_{\rm old}\end{pmatrix}.
\]
On the two copies of the $[k]_q$-eigenspace its eigenvalues are
$[k+1]_q,[k-1]_q$, with sum $(q+q^{-1})[k]_q$ and product
$[k]_q^2-1$. The patterns $00,11$ preserve the parity
$\Pi_i\Pi_{i+1}$, whereas $10,01$ reverse it. Induction gives
all the indices $-r,\ldots,r$ and parity $(-1)^k$ on the
$[k]_q$-eigenspace.

The patterns $00,11$ contribute weights $1,q^{-4j}$ at index $k$.
On the other two summands the weight from the new column is
$q^{-2j}$ times the identity, so each index $k\pm1$ receives
weight $q^{-2j}$. Hence the normalized generating function is
multiplied by
\[
 \frac{1+q^{-4j}+q^{-2j}(z+z^{-1})}{(1+q^{-2j})^2}.
\]
Taking the product over $0\leq j<r$ gives \eqref{gen}.
In particular, $N_i$ and $n_i-n_{i+1}$ have the same distribution
with respect to $\tau_r$.
\end{proof}

Put $v=q^{1/2}$, choose $\xi\in\C$ with $\xi^2=-1$, and write
$[X,Y]_v=vXY-v^{-1}YX$. For $k\in\Z$ set
$d_k=\xi^kq^{k^2/2}$ and put
\[
 S_i=\sum_{k=-r}^r d_k P_{[k]_q},\qquad
 \operatorname{Ad}(S_i)(L)=S_iLS_i^{-1}.
\]
With $Q=q$ and $(-Q)^{1/2}=\xi v$, the scalars $d_k$ are the
eigenvalues of the inverse $\mathrm{i}$quantum Weyl group operator
in \cite{Spin}.
The $(k,l)$ block of $L$ relative to $N_i$ is
$P_{[k]_q}L P_{[l]_q}$.

\begin{lem}\label{conjugate}
The conjugation $\operatorname{Ad}(S_i)$ preserves $\tau_r$,
permutes the $\Pi_a$ by $(i,i+1)$ and satisfies
\begin{equation}\label{braid}
 \operatorname{Ad}(S_i)(\mathsf{C}_j)=
 \begin{cases}
  \xi[\mathsf{C}_i,\mathsf{C}_j]_v&i\sim j,\\
  \mathsf{C}_j&\text{otherwise}.
 \end{cases}
\end{equation}
For $i\sim j$, the $(k,l)$ block of $\mathsf{C}_j$ relative to
$N_i$ vanishes unless $|k-l|=1$.
\end{lem}
\begin{proof}
Since $Q_r$ commutes with $\mathsf C_i$, it commutes with $S_i$,
so $\operatorname{Ad}(S_i)$ preserves $\tau_r$. If $i\sim j$, the $(k,l)$
block of \eqref{rel} with respect to $N_i$ implies that a nonzero
$(k,l)$ block of $\mathsf{C}_j$ satisfies
\[
 [k]_q^2-(q+q^{-1})[k]_q[l]_q+[l]_q^2=1 .
\]
The two roots for $[l]_q$ are $[k-1]_q$ and $[k+1]_q$. In either
case $d_k/d_l=\xi(v[k]_q-v^{-1}[l]_q)$, giving \eqref{braid}.
For $i=j$ or $a_{ij}=0$, $\mathsf{C}_j$ commutes with $\mathsf{C}_i$
and hence with $S_i$.

The operator $\Pi_i$ anticommutes with $\mathsf{C}_i$ by \eqref{C},
so it interchanges the indices $k$ and $-k$. Since
$d_{-k}/d_k=(-1)^k$, \cref{law} gives
$\operatorname{Ad}(S_i)(\Pi_i)=\Pi_i(-1)^{N_i}=\Pi_{i+1}$. Similarly
$\operatorname{Ad}(S_i)(\Pi_{i+1})=\Pi_i$. The remaining $\Pi_a$ commute
with $\mathsf{C}_i$.
\end{proof}

\subsection{Independence of the parities}
\begin{lem}\label{cutoff}
If $\ell(w)<2r$, then $\tau_{r,\underline{p}}(\mathsf{C}_w)=\tau_r(\mathsf{C}_w)$ for every $\underline{p}$.
For $m=2$ the equality can fail at length $2r$.
\end{lem}
\begin{proof}
The projection onto $T_{\underline{p}}$ is
$2^{-m}\prod_a(1+(-1)^{p_a}\Pi_a)$. By \eqref{mass} it suffices
to prove, for $q>1$, that
\[
 \tr\left(Q_r\prod_{a\in A}\Pi_a\,\mathsf{C}_w\right)=0
             \qquad(\varnothing\ne A\subseteq\{1,\ldots,m\}).
\]
Fix $a\in A$. By \cref{conjugate}, the composition
$\operatorname{Ad}(S_1\cdots S_{a-1})$, acting from right to left,
carries $\Pi_a$ to $\Pi_1$ and maps the $\Pi_b$ for
$b\in A\setminus\{a\}$ to distinct operators among
$\Pi_2,\ldots,\Pi_m$, preserving the weighted trace.

The image of each letter is a sum of monomials containing at most
one $\mathsf{C}_1$. Indeed, for $j<a-1$,
\[
 \operatorname{Ad}(S_j S_{j+1})(\mathsf{C}_j)
 =-[[\mathsf{C}_j,\mathsf{C}_{j+1}]_v,\mathsf{C}_j]_v
 =\mathsf{C}_{j+1}
\]
by \eqref{rel}, and the remaining conjugations fix the corresponding
letters. For $j>a$ all conjugations fix $\mathsf{C}_j$. For $j=a-1$
or $a$ in range, \eqref{braid} introduces each smaller index once
in each monomial. If $a=1$ the conjugation is the identity. Thus
each monomial contains fewer than $2r$ occurrences of $\mathsf{C}_1$.

In the expansion \eqref{C}, fix a column and a direction for each
exchange between rows $1$ and $2$. An exchange at $k$ flips the first
bit in that column and contributes the factor $q^{\sum_{j<k}b_{1j}}$
from the first row. No other generator involves this row. A diagonal
entry requires an even number $2a_j$ of flips at every column $j$.
If $a_j=0$, the first bit in column $j$ affects neither the allowed
exchanges nor the other rows. Setting this bit to one contributes
$q^{2\sum_{k>j}a_k}$ from the exchanges, $q^{-2(r-j)}$ from $Q_r$
and $-1$ from $\Pi_1$. Summing over its two possible values gives
\[
 1-q^{2f(j)},\qquad f(j)=\sum_{k>j}a_k-(r-j).
\]
We have $f(r)=0$, $f(0)=\sum_k a_k-r<0$ and
$f(j-1)=f(j)+a_j-1$. At the first step from $f(j)\geq0$ to
$f(j-1)<0$ necessarily $f(j)=a_j=0$. The sum over this bit
vanishes, as required. Hence
\[
 \tr_{T_{\underline{p}}}
 (Q_r(\mathsf{C}_w)_{\underline{p},\underline{p}})
      =2^{-m}\tr(Q_r\mathsf{C}_w).
\]
Division by \eqref{mass} gives the equality for all real $q>1$,
hence as a rational identity.

For $m=2$ put $x=q^{N_1}$. For $a\in\Z$, \eqref{gen}
at $z=-q^{2a}$ gives
\[
 \tau_r(\Pi_1\Pi_2 x^{2a})
   =\prod_{j=0}^{r-1}
       \frac{(1-q^{2a-2j})(1-q^{-2a-2j})}{(1+q^{-2j})^2}.
\]
For $|a|<r$ the product vanishes. In the expansion of
$(x-x^{-1})^{2r}$ only $x^{2r}$ and $x^{-2r}$ contribute to the
signed trace. Both have coefficient one and the same nonzero signed
trace. Hence $\tau_r(\Pi_1\Pi_2\mathsf{C}_1^{2r})\ne0$, since
$\mathsf{C}_1=(x-x^{-1})/(q-q^{-1})$. If all four normalized
traces were equal, their alternating sum would vanish, contrary
to \eqref{mass} and this inequality.
\end{proof}

\subsection{Moments for nonadjacent colors}
\begin{lem}\label{onecolor}
The traces $\tau$ and $W$ agree on words whose distinct colors are
pairwise nonadjacent.
\end{lem}
\begin{proof}
Fix $i$ and put $x=q^{N_i}$, so $\mathsf{C}_i=(x-x^{-1})/(q-q^{-1})$.
By \eqref{gen}, for each $a\in\Z$ and $q>1$,
\begin{equation}\label{mgf}
 \lim_{r\to\infty}\tau_r(x^{2a})=
 \prod_{j\geq0}\frac{(1+q^{2a-2j})(1+q^{-2a-2j})}{(1+q^{-2j})^2}
 =\frac{q^{a^2+a}+q^{a^2-a}}2 .
\end{equation}
For $a>0$ the product reduces to
$\prod_{b=1}^a(1+q^{2b})/\prod_{b=0}^{a-1}(1+q^{-2b})$.
The symmetry $x\leftrightarrow x^{-1}$ in \eqref{gen} gives the
case $a<0$ and the vanishing of $\tau_r(\mathsf{C}_i^{2l+1})$.

Put $Q_0=q^2$ and $[n]^+_{Q_0}=\sum_{j=0}^{n-1}Q_0^j$. Write
$g(n,j)=\genfrac{[}{]}{0pt}{}{n}{j}_{Q_0}=
\prod_{k=1}^j(1-Q_0^{n-k+1})/(1-Q_0^k)$ for $0\leq j\leq n$
and $g(n,j)=0$ otherwise. Define monic polynomials by
\[
 P_0=1,\quad P_1=X,\qquad
 XP_n=P_{n+1}+\frac{[n]^+_{Q_0}}{1-q^{-2}}P_{n-1}\quad(n\geq1).
\]
Since $(q-q^{-1})^2[n]^+_{Q_0}/(1-q^{-2})=Q_0^n-1$,
the Gaussian recurrence gives
\[
 (q-q^{-1})^n P_n\left(\frac{x-x^{-1}}{q-q^{-1}}\right)
 =\sum_{j=0}^n(-1)^j\genfrac{[}{]}{0pt}{}{n}{j}_{Q_0}x^{n-2j}.
\]
Indeed, the recurrence for $P_n$ amounts to
\[
 g(n+1,j)=g(n,j)+g(n,j-1)+(Q_0^n-1)g(n-1,j-1).
\]
The product formula reduces the last two terms to
$Q_0^{n-j+1}g(n,j-1)$, giving the Gaussian recurrence.

For $n=2d>0$ the two summands on the right of \eqref{mgf}
contribute equally under $j\leftrightarrow 2d-j$. Thus
\[
 \begin{aligned}
 (q-q^{-1})^{2d}\tau(P_{2d}(B_i))
 &=q^{d^2+d}\sum_{j=0}^{2d}(-1)^j Q_0^{\binom j2-dj}g(2d,j)\\
 &=q^{d^2+d}\prod_{l=0}^{2d-1}(1-Q_0^{l-d})=0.
 \end{aligned}
\]
Indeed, induction on $n$ gives the coefficient
$(-1)^jQ_0^{\binom j2}g(n,j)$ of $z^j$ in
$\prod_{l=0}^{n-1}(1-Q_0^l z)$. Taking $z=Q_0^{-d}$ and $n=2d$
gives the product, whose factor at $l=d$ vanishes. For odd $n$
the polynomial $P_n$ is odd.
Consequently $\tau(P_n(B_i))=0$ for all $n>0$.

It follows that $\tau(B_i^l)$ is the coefficient of $P_0$ in $X^l$.
Starting at $P_0$, multiplication by $X$ raises the index $n$ by
one with coefficient one or, for $n>0$, lowers it by one with coefficient
$[n]^+_{Q_0}/(1-q^{-2})$. A rise opens a chord. A fall closes
one of the $n$ open chords, with weight $Q_0^j/(1-q^{-2})$ if
$j$ more recently opened chords are still open. These are precisely the crossings
counted at this step, and summing over the $n$ choices gives the
lowering coefficient. Since $Q_0=q^{a_{ii}}$, the paths ending
at $P_0$ give the rank one matching formula \eqref{wick} of
Brundan, Wang and Webster \cite{NB}.

Distinct nonadjacent colors act on disjoint pairs of rows.
The normalized trace factors over these pairs, as does the sum
in \eqref{wick} since crossings between distinct colors have
weight one. The identity holds over $\Q(q)$ by \cref{rational}.
\end{proof}

\subsection{Regularity at \texorpdfstring{$q=1$}{q=1}}\label{mixed}
By \cref{onecolor}, $\tau-W$ vanishes on the subalgebra
generated by $B_1,B_3,\ldots$. To reduce to a Cartan
subalgebra of $\mathfrak{so}_m(\C)$ we bound the poles of both
traces at $q=1$.

Set $q=e^{h^2}$ and $v=e^{h^2/2}$. This embeds $\Q(q)$ in
$\C((h))$, since $e^{h^2}-1$ has order two and every nonzero
polynomial in $q$ has finite order at $q=1$. Extend both traces
$W$ and $\tau$ by $\C((h))$-linearity to
$\C((h))\otimes_{\Q(q)}\mathbf{U}^{\mathrm{i}}$. As
$W(B_i^2)=(1-q^{-2})^{-1}$, we have $W(h^2B_i^2)=\tfrac12+O(h^2)$.
We use the same factor $h$ for a single generator and for each
iterated bracket. With the notation of \cref{conjugate}, set
for $1\leq a<b\leq m$
\[
 e_i=\xi B_i,\qquad Z_{a,a+1}=e_a,\qquad
 Z_{ab}=[e_a,Z_{a+1,b}]_v\quad(b>a+1),\qquad X_{ab}=hZ_{ab}.
\]
For the iterated brackets $Z_{ab}$ and their commutation
relations, see Gavrilik and Iorgov \cite{GI}.
The factor $\xi$ gives $[e_i,[e_i,e_j]]=-e_j$ at $q=1$
for $i\sim j$ by \eqref{rel}. Let $\mathcal R$ be the
$\C[[h]]$-subalgebra of $\C((h))\otimes_{\Q(q)}\mathbf{U}^{\mathrm{i}}$
generated by the $X_{ab}$. Its elements are finite sums of monomials
with coefficients in $\C[[h]]$.

\begin{lem}\label{regular}
Both $W$ and $\tau$ map $\mathcal R$ into $\C[[h]]$.
\end{lem}
\begin{proof}
\emph{The matching trace.}
In a product of $k$ generators $X_{ab}$, each factor contributes
a block of $b-a$ letters, with each color from $a$ to $b-1$
occurring once. Let $L$ be the total length. Label the letters by
block and color. If no matching exists, the trace is zero. Fix a
matching of these labels. Each chord joins two distinct blocks,
and the factor $h^k(1-q^{-2})^{-L/2}$ has order $k-L$ in $h$.

The expansion of the brackets involves $M=L-k$ binary choices.
In each block insert the letters in decreasing order, placing each
new letter at the left or the right of the word already formed.
Each choice contributes $v$ or $-v^{-1}$. After extracting the
signs, each bracket factor is $1+O(h^2)$ and depends on one
choice. The factor in \eqref{wick} for a pair of chords is also
$1+O(h^2)$ and depends on at most two choices. Indeed, the order
of the endpoints can vary only in blocks common to the two chords.
Within such a block it is determined by the position chosen for
the smaller letter.

Expand each factor as one plus its remainder. A product of
remainders independent of any one choice cancels in the signed
sum over that choice. Thus every surviving product contains at
least $\lceil M/2\rceil$ remainders and has order at least $M$,
cancelling the possible pole of order $L-k$.

\emph{The spin trace.}
For real $h>0$ give the space with basis $\{e_{\mathbf{J}}\}$ the
Hermitian inner product for which this basis is orthonormal.
For an operator $A$ commuting with $Q_r$ put
$\|A\|_p=\tau_r(|A|^p)^{1/p}$ for $1\leq p<\infty$, where
$|A|=(A^\dagger A)^{1/2}$ and $\dagger$ denotes the adjoint for
this inner product. H\"older's inequality for these norms follows from the
Schatten inequality on each eigenspace of $Q_r$ and scalar
H\"older applied to the weighted sum. By \cref{onecolor},
\[
         \limsup_{r\to\infty}\|h\mathsf{C}_i\|_p=O_p(1)
                       \qquad(h\to0^+).
\]
For $p=2l$ this follows from \eqref{wick} and
$h^{2l}(1-q^{-2})^{-l}=O(1)$. The other exponents follow by
monotonicity since $\tau_r(1)=1$.

Let $Y_{ab}$ be the matrix obtained in the expression for $X_{ab}$
by substituting $\mathsf C_i$ for $B_i$ and $v=e^{h^2/2}$.
For $b>a+1$ put $D=Y_{a+1,b}$.
In every word of $D$ the letter $\mathsf{C}_{a+1}$ occurs exactly
once and all other letters commute with $\mathsf{C}_a$. By
\cref{conjugate}, the only nonzero blocks of $D$ relative to
$N_a$ have $k-l=\pm1$. Let $D_\pm$ be the respective sums of
these blocks. The unitary $U=\xi^{N_a}$ commutes with $Q_r$.
Conjugation by $U$ multiplies the $(k,l)$ block by $\xi^{k-l}$,
so
\[
 D_\pm=\tfrac12(D\mp\xi UDU^{-1}),\qquad
 \|D_\pm\|_p\leq\|D\|_p .
\]
Applying \eqref{braid} to the unique
occurrence of $\mathsf{C}_{a+1}$ in each word gives
\[
 S_a D S_a^{-1}=\xi(v\mathsf{C}_a D-v^{-1}D\mathsf{C}_a)=Y_{ab}.
\]
Since the $(k,l)$ block acquires the factor $d_k/d_l$, we have
\[
 Y_{ab}=g_+(N_a)D_++g_-(N_a)D_-,\qquad
 g_\pm(k)=d_k/d_{k\mp1}.
\]
Using $q^{|k|}-q^{-|k|}=(q-q^{-1})|[k]_q|$ gives
\[
 |d_k/d_{k\mp1}|\leq q^{1/2}q^{|k|}
      \leq q^{1/2}\big(1+(q-q^{-1})|[k]_q|\big).
\]
Hence
$\|g_\pm(N_a)\|_{2p}\leq q^{1/2}
(1+(q-q^{-1})\|\mathsf C_a\|_{2p})$ by the spectral decomposition
of $\mathsf C_a$. The triangle inequality and H\"older's inequality
with exponents $2p,2p$ give
\[
 \|Y_{ab}\|_p\leq 2q^{1/2}
 \left(1+\frac{q-q^{-1}}h\|h \mathsf{C}_a\|_{2p}\right)\|Y_{a+1,b}\|_{2p}.
\]
Taking the upper limit in $r$ at fixed $h>0$ and using
$(q-q^{-1})/h=O(h)$ gives
$\limsup_{r\to\infty}\|Y_{ab}\|_p=O_p(1)$ as $h\to0^+$
by induction on $b-a$, simultaneously for all $p$.

For a product of $k>0$ such operators, H\"older's inequality
$|\tau_r(Y_1\cdots Y_k)|\leq\prod_i\|Y_i\|_k$ therefore bounds
its limiting trace as $h\to0^+$. By \cref{rational} the limit is
a finite linear combination of $h^kv^l\tau(B_w)$ and is meromorphic
at zero. Boundedness on the positive real axis excludes a pole.
Since $\tau(1)=1$, the assertion for $\mathcal R$ follows by
$\C[[h]]$-linearity, without evaluating formal coefficients at
real values of $h$.
\end{proof}

\subsection{The adjoint action modulo \texorpdfstring{$h$}{h}}
Write $[X,Y]=XY-YX$ and $\operatorname{ad}(X)(Y)=[X,Y]$.
For $1\leq a<b\leq m$, the matrices
$J_{ab}=\mathrm E_{ab}-\mathrm E_{ba}$, with $\mathrm E_{ab}$ the
matrix units, form a basis of the Lie algebra $\mathfrak{so}_m(\C)$
of skew-symmetric matrices. Write $\overline X_{ab}$ for the
class of $X_{ab}$ modulo $h\mathcal R$.

\begin{lem}\label{special}
The derivations $[e_i,-]$ preserve $\mathcal R$ and induce the
actions of $J_{i,i+1}$ on $\mathcal R/h\mathcal R$ under the
equivariant surjection of commutative algebras
\begin{equation}\label{sym}
 \operatorname{Sym}(\mathfrak{so}_m(\C))\longrightarrow
       \mathcal R/h\mathcal R,\qquad J_{ab}\longmapsto\overline X_{ab}.
\end{equation}
\end{lem}
\begin{proof}
For $i\sim j$ the $e_i$ satisfy \eqref{rel} with right hand side
$-e_j$. Since $[X,[Y,Z]_v]_v=[[X,Y]_v,Z]_v$ whenever $XZ=ZX$,
commutation of distant generators gives
$Z_{ab}=[Z_{a,b-1},e_{b-1}]_v$ for $b>a+1$. For these indices
\begin{equation}\label{ends}
 [Z_{ab},e_a]_v=Z_{a+1,b},\qquad [e_{b-1},Z_{ab}]_v=Z_{a,b-1}.
\end{equation}
Indeed, with $X=e_a$, $Y=Z_{a+1,b}$, we have
$[[X,Y]_v,X]_v=(q+q^{-1})XYX-X^2Y-YX^2=Y$, since each word of
$Y$ contains exactly one neighbor of $X$ and its remaining letters
commute with $X$. The same calculation for $[X,[Y,X]_v]_v$
with $X=e_{b-1}$ and $Y=Z_{a,b-1}$ gives the second identity.

For $a<i<b-1$ we have $[e_i,Z_{ab}]=0$. Indeed, $e_i$ commutes
with the outer letters at distance greater than one. Using the
two recursions for $Z_{ab}$ reduces the identity to
\[
          [Y,qXYZ-XZY-YZX+q^{-1}ZYX]=0,
\]
where $X=e_{i-1}$, $Y=e_i$, $Z=e_{i+1}$. From $XZ=ZX$,
$(q+q^{-1})YXY=Y^2X+XY^2+X$ and the analogous identity for
$YZY$ we obtain
\[
 YXYZ-XYZY=YZYX-ZYXY=(Y^2XZ-XZY^2)/(q+q^{-1}).
\]
The commutator with $-XZY-YZX$ is $XZY^2-Y^2XZ$, cancelling
the other two terms.

Since $v^{\pm1}-1\in h^2\C[[h]]$, replacing a quantum bracket
of $e_i$ and $Z_{ab}$ by their commutator changes its product
with $h$ by an element of $h\mathcal R$. For example,
\[
 h(v-1)e_i Z_{ab}=\frac{v-1}{h}X_{i,i+1}X_{ab}\in h\mathcal R .
\]
The defining recursions and \eqref{ends} therefore give
$[e_i,\mathcal R]\subseteq\mathcal R$. For $b>a+1$ the only
possibly nonzero brackets modulo $h\mathcal R$ are
\[
 \operatorname{ad}(e_i)(X_{ab})\equiv
 \begin{cases}
 X_{a-1,b}&i=a-1,\\
 -X_{a+1,b}&i=a,\\
 X_{a,b-1}&i=b-1,\\
 -X_{a,b+1}&i=b .
 \end{cases}
\]
Only indices in range occur. For $b=a+1$ only the exterior
cases $i=a-1,b$ remain, since $[e_a,e_a]=0$. These formulas
agree with the brackets $[J_{i,i+1},J_{ab}]$.

Since $[X_{i,i+1},\mathcal R]\subset h\mathcal R$, the classes
$\overline X_{i,i+1}$ are central. Derivations preserve the center,
and successive applications of the exterior brackets yield every
$\overline X_{ab}$ from such a class. The quotient is therefore
commutative, and \eqref{sym} is a surjective algebra homomorphism.
By the bracket formulas, \eqref{sym} carries the derivation
$\operatorname{ad}(J_{i,i+1})$ to the derivation induced by
$[e_i,-]$. Its kernel is stable under the Lie algebra generated
by the $J_{i,i+1}$, namely
$\mathfrak{so}_m(\C)$, giving the asserted action on the quotient
without any flatness assumption.
\end{proof}

\begin{proof}[Proof of \cref{moment}]
Suppose $L=\tau-W$ is nonzero on $\mathcal R$. By \cref{regular},
the orders of its nonzero values have a minimum $d\geq0$.
Since $L(h\mathcal R)\subset h^{d+1}\C[[h]]$, the coefficient
$[h^d]L$ induces a nonzero functional on $\mathcal R/h\mathcal R$.
Both traces are defined on the ambient algebra, so
$L([e_i,x])=0$ for $x\in\mathcal R$ even if $e_i\notin\mathcal R$.
By \cref{special} the pullback along \eqref{sym} is a nonzero
adjoint-invariant functional on $\operatorname{Sym}(\mathfrak{so}_m(\C))$.
By \cref{onecolor} it vanishes on $\operatorname{Sym}(\mathfrak h)$, where
$\mathfrak h=\operatorname{span}_{\C}
\{J_{2s-1,2s}\mid 1\leq s\leq\lfloor m/2\rfloor\}$,
since $X_{i,i+1}=\xi h B_i$ and the odd colors are pairwise
nonadjacent.

Let $P_l(x)$ be the value of this functional on $x^l$. Its
derivative in the direction $[y,x]$ is zero, since the derivative
of $x^l$ in this direction is $\operatorname{ad}(y)(x^l)$.
Thus $P_l$ is constant along the orbits of the real plane rotations.
These generate $\mathrm{SO}_m(\mathbb R)$ by orthogonal elimination.

Every real skew-symmetric matrix $x$ is orthogonally conjugate
to a matrix in $\mathfrak h$. Indeed, on the eigenspace of
$-x^2$ for an eigenvalue $a^2>0$, $x/a$ is an orthogonal
complex structure. A unit vector and its image span an invariant
plane, and induction on the orthogonal complement gives the
remaining planes. The zero eigenspace is $\ker x$. A coordinate
reflection normalizing $\mathfrak h$ corrects the determinant
if necessary. Hence $P_l$ vanishes on all real skew-symmetric
matrices and, by polynomiality, on their complexification.
The coefficient of $t_1\cdots t_l$ in $P_l(\sum_j t_jx_j)$ is
$l!$ times the value of the functional on $x_1\cdots x_l$.
Hence the functional vanishes in every degree, a contradiction.

Therefore $\tau=W$ on $\mathcal R$. For a word $w=i_1\cdots i_l$,
\[
 X_{i_1,i_1+1}\cdots X_{i_l,i_l+1}=(\xi h)^l B_w.
\]
Cancelling $(\xi h)^l$ and using the injectivity of $q\mapsto e^{h^2}$
gives $\tau(B_w)=W(B_w)$ in $\Q(q)$. The assertion follows
from \cref{rational,cutoff}.
\end{proof}

\footnotesize
\raggedbottom
\AddToHook{cmd/thebibliography/after}{\setlength{\rightskip}{0pt plus 1em}}
\bibliographystyle{alpha}
\bibliography{AI_canonical_basis}

\end{document}